\documentclass[11pt,a4paper]{article}
\usepackage[left=26mm,right=26mm,top=25mm,bottom=26mm,headheight=15pt]{geometry}
\usepackage{amsmath,amssymb,amsthm,mathtools,mathrsfs,bm}
\usepackage{enumitem,titlesec,xurl,needspace,caption}
\titleformat{\section}[block]{\normalfont\Large\bfseries\filcenter}{\thesection}{0.7em}{}
\titleformat{\subsection}[block]{\normalfont\large\bfseries\filright}{\thesubsection}{0.7em}{}
\titlespacing{\section}{0pt}{2.6ex plus 0.8ex minus 0.3ex}{1.3ex plus 0.3ex}
\titlespacing{\subsection}{0pt}{2.0ex plus 0.6ex minus 0.2ex}{0.9ex plus 0.2ex}
\usepackage[unicode,colorlinks=true,linkcolor=blue,citecolor=blue,urlcolor=blue]{hyperref}
\hypersetup{bookmarksnumbered=true,pdftitle={Algebraic Dependence of Meromorphic Functions Sharing Four Values},
  pdfauthor={Zhi-Tao Wen, Shi-Jian Wu, Qing-Ye Yao}}
\allowdisplaybreaks[2]
\setlist[enumerate]{label=\textup{(\roman*)},ref=\textup{(\roman*)},
  leftmargin=2.5em,itemsep=0.2em,topsep=0.3em}
\theoremstyle{plain}
\newtheorem*{TheoremA}{Theorem A}
\newtheorem*{TheoremB}{Theorem B}
\newtheorem{theorem}{Theorem}[section]
\newtheorem{proposition}[theorem]{Proposition}
\newtheorem{lemma}[theorem]{Lemma}
\newtheorem{corollary}[theorem]{Corollary}
\theoremstyle{definition}

\theoremstyle{remark}

\newtheorem*{remarknote}{Remark}

\numberwithin{equation}{section}
\newcommand{\C}{\mathbb C}
\newcommand{\R}{\mathbb R}
\newcommand{\Z}{\mathbb Z}
\newcommand{\HH}{\mathbb H}
\newcommand{\dd}{\,\mathrm d}
\newcommand{\PSL}{\mathrm{PSL}_2}
\newcommand{\bN}{\overline N}
\DeclareMathOperator{\ord}{ord}

\title{Algebraic Dependence of Meromorphic Functions\\
       Sharing Four Values}
\author{Zhi-Tao Wen\thanks{Zhi-Tao Wen is supported by the National Natural Science Foundation of China (No.~12471076).},
        Shi-Jian Wu and Qing-Ye Yao\thanks{Qing-Ye Yao is the corresponding author.}}
\date{}

\begin{document}
\setlength{\parindent}{1.5em}
\maketitle

\begin{abstract}
Let $f$ and $g$ be nonconstant meromorphic functions on $\C$ that share four distinct values ignoring multiplicities.
We prove that $f$ and $g$ are algebraically dependent over $\C$.
Moreover, we determine all possible irreducible polynomial relations between $f$ and $g$ up to a common M\"obius transformation.
In particular, this settles a question of Gundersen: if one of the four values is shared counting multiplicities, then so are the other three.
\end{abstract}
\noindent\textbf{Keywords.} Meromorphic function, shared value, algebraic dependence, four-value theorem, Nevanlinna theory, hyperbolic metric, Riemann surface.
\par\smallskip\noindent\textbf{MSC 2020.} Primary 30D35. Secondary 30F10.

\section{Introduction}\label{sec:main}

\subsection{Background and main results}\label{subsec:background}

Let $f,g\colon\C\to\widehat{\C}$ be nonconstant meromorphic functions, where $\widehat{\C}=\C\cup\{\infty\}$.
Nevanlinna's value distribution theory~\cite{Nev1925}, a milestone in twentieth-century complex analysis, relates the growth of a meromorphic function to the distribution of its $a$-points.
For $a\in\widehat{\C}$, we say that $f$ and $g$ \emph{share $a$ ignoring multiplicities} (IM) if $f^{-1}(a)=g^{-1}(a)$ as sets.
In~1926, Nevanlinna determined how many shared values suffice to force $f\equiv g$.

\begin{TheoremA}[Nevanlinna's five-value theorem {\cite[Satz~2, pp.~372--373]{Nev}}]
If $f$ and $g$ share five distinct values IM, then $f\equiv g$.
\end{TheoremA}

The number five in Theorem~A is sharp.
As Nevanlinna \cite[p.~373]{Nev} observed, the distinct functions $f(z)=e^z$ and $g(z)=e^{-z}$ share $0,1,-1,\infty$ IM.
The hypotheses of Theorem~A concern only the locations of the $a$-points.
It is natural to ask how $f$ and $g$ are related if they share four distinct values with the same multiplicities.

For $a\in\widehat{\C}$, we say that $f$ and $g$ \emph{share $a$ counting multiplicities} (CM) if they share $a$ IM and have the same multiplicity at every common $a$-point.
In the preceding example, $f$ and $g$ share all four values CM.
Although $f\not\equiv g$, they are related by the M\"obius transformation $w\mapsto 1/w$.
Nevanlinna \cite[pp.~377--378]{Nev} extended a uniqueness theorem of P\'olya \cite[pp.~19--21]{Polya} for entire functions of finite genus to meromorphic functions and obtained the following result.

\begin{TheoremB}[Nevanlinna's four-value theorem {\cite[Satz~5, p.~378]{Nev}}]
If $f$ and $g$ share four distinct values CM, then $g\equiv M\circ f$ for some M\"obius transformation $M$.
\end{TheoremB}

Suppose that $f$ and $g$ share four distinct values IM.
It is natural to ask how many of these values must also be shared CM for the conclusion of Theorem~B to hold.
Gundersen~\cite{Gundersen} proved that three suffice and later reduced this number to two~\cite{GundersenFour,GundersenCorrection}.
Mues \cite{Mues} gave an independent proof of the latter result.
Gundersen \cite[Question~3.5]{GundersenQuestions} asked whether it suffices to share one value CM and the other three IM.
Mues \cite{Mues} and Gundersen \cite{GundersenOne} obtained partial results under additional hypotheses on the distribution of the shared points.
For recent work on this question, see Fang et al.~\cite{FangEtAl} and Li, Wang and Yi~\cite{LiWangYi}.

In~1926, Nevanlinna~\cite[p.~386]{Nev} asked whether the condition on multiplicities in his four-value theorem could be dropped altogether.
In~1979, Gundersen~\cite[pp.~458--459]{Gundersen} answered this question in the negative.
He constructed two functions rational in $e^z$ that share four distinct values IM but are not related by any M\"obius transformation.
Steinmetz \cite[p.~94, following Theorem~2]{SteinTriple} and Reinders \cite{Reinders} later constructed elliptic counterexamples (see also \cite[Examples~3 and~4, p.~83]{SteinCurves}).

A M\"obius relation is a special case of an algebraic relation.
In each of the above counterexamples, $f$ and $g$ are still \emph{algebraically dependent over $\C$}, that is, $P(f,g)\equiv0$ for some nonzero polynomial $P\in\C[X,Y]$.
Motivated by this observation and Steinmetz's discussion of which pairs of meromorphic functions can share four distinct values~IM
  (see \cite[p.~103]{SteinBook} and \cite[\S9, p.~94]{SteinCurves}), we prove that algebraic dependence always holds.

\begin{theorem}\label{thm:main}
If two nonconstant meromorphic functions $f$ and $g$ on $\C$ share four distinct values IM, then they are algebraically dependent over $\C$.
\end{theorem}

The number four in Theorem~\ref{thm:main} is sharp.
As Suzuki and Zieve~\cite[Example~1.5, p.~3]{SuzukiZieve} observed, the functions
$$
  f(z)=\frac{e^{z^2}-1}{e^z-1},\qquad g(z)=\frac{e^{-z^2}-1}{e^{-z}-1}
$$
share $0,1,\infty$ CM and are algebraically independent over $\C$.

We now determine all polynomial relations between the functions in Theorem~\ref{thm:main}.

% The equation defining C_i is numbered (1.i), starting with the diagonal.
\setcounter{equation}{-1}
\Needspace{8\baselineskip}
\begin{corollary}\label{cor:models}
\setlength{\abovedisplayskip}{8pt plus 2pt minus 3pt}
\setlength{\belowdisplayskip}{8pt plus 2pt minus 3pt}
Let $f$ and $g$ be as in Theorem~\ref{thm:main}, and let $A_0$ be the set of four shared values.
If $f\equiv g$, then $(X,Y)=(f,g)$ satisfies
\begin{equation}\label{eq:model-diagonal}
  X-Y=0.
\end{equation}
Otherwise, there is a M\"obius transformation $M_0$ such that one of the following four cases holds for $X=M_0\circ f$, $Y=M_0\circ g$ and $A=M_0(A_0)$.
\begin{enumerate}[leftmargin=*,widest=iv,nosep,endpenalty=10000]
  \item\label{it:mobius}
    $A=\{0,1,-1,\infty\}$.
    The two possible equations are
    \begin{gather}
      XY=1, \label{eq:model-reciprocal}\\
      X+Y=0. \label{eq:model-negative}
    \end{gather}
  \item\label{it:gundersen}
    $A=\{0,1,-1/8,\infty\}$.
    The two possible equations are
    \begin{gather}
      X^2+6XY+Y-8XY^2=0, \label{eq:model-gundersen}\\
      Y^2+6XY+X-8YX^2=0. \label{eq:model-gundersen-transpose}
    \end{gather}
  \item\label{it:reinders}
    $A=\{0,1,-1,\infty\}$ and
    \begin{equation}\label{eq:model-reinders}
      (Y-X)^4-16XY(X^2-1)(Y^2-1)=0.
    \end{equation}
  \item\label{it:steinmetz}
    $A=\{0,1,\lambda,\infty\}$, where $\lambda=(1+i\sqrt{3})/2$, and
    \begin{equation}\label{eq:model-steinmetz}
      P_S(X,Y)=0,
    \end{equation}
    where $D_\lambda(t)=t(t-1)(t-\lambda)$ and
    $$
      \begin{aligned}
        P_S(X,Y)={}&(X-Y)^6+81D_\lambda(X)D_\lambda(Y)\\
        &\times\bigl[(X+Y)\bigl((1-2\lambda)XY+2-\lambda\bigr)\\
        &\hphantom{\times\bigl[}{}+(\lambda-1)(X^2+4XY+Y^2)\bigr].
      \end{aligned}
    $$
\end{enumerate}
Each case occurs.
In the indicated coordinates, every polynomial relation for the pair is a multiple of the corresponding irreducible polynomial.
\end{corollary}

In fact, we can use Corollary~\ref{cor:models} to prove that if $f$ and $g$ share four distinct values IM and one of them CM, then they share all four CM.
This answers Gundersen's question~\cite[Question~3.5]{GundersenQuestions}.
The CM condition can be weakened further.
For each shared value $a$, let $E_a^{=}$ denote the set of common $a$-points at which $f$ and $g$ have the same multiplicity.
It suffices that $\tau(a)>1/3$ for one of the four values, where $\tau(a)$ is the \emph{relative density} of $E_a^{=}$ among the common $a$-points, defined by
$$
  \tau(a)=\lim_{\substack{r\to\infty\\ r\notin\mathcal E}} \frac{\bN(r,E_a^{=})}{\bN(r,a)},
$$
provided the limit exists for some set $\mathcal E\subset[1,\infty)$ of finite linear measure.
Here $\bN(r,E_a^{=})$ and $\bN(r,a)$ denote reduced counting functions (see~\cite[Section~1]{SteinSurvey}).
If both $f$ and $g$ omit $a$, we set $\tau(a)=1$.

\begin{corollary}\label{cor:density}
Let $f$ and $g$ be as in Theorem~\ref{thm:main}.
The four relative densities exist and are equal.
Their common value is $1$ if $g$ is a M\"obius transformation of $f$, $0$ in cases~\ref{it:gundersen} and~\ref{it:reinders} of Corollary~\ref{cor:models}, and $1/3$ in case~\ref{it:steinmetz}.
\end{corollary}

If $g$ is not a M\"obius transformation of $f$, it follows from Corollary~\ref{cor:density} that $\tau(a)\le 1/3$ for each of the four shared values $a$.
We thus obtain the following quantitative answer to Gundersen's question.

\begin{corollary}\label{cor:cm}
Let $f$ and $g$ be as in Theorem~\ref{thm:main}.
If $\tau(a)>1/3$ for one of the four values, then $f$ and $g$ share all four CM and $g\equiv M\circ f$ for some M\"obius transformation $M$.
\end{corollary}

\begin{remarknote}
The bound $1/3$ in Corollary~\ref{cor:cm} is sharp.
Take two of Steinmetz's elliptic functions~\cite[pp.~94--96]{SteinTriple}.
For each shared value $a$, the multiplicity pairs in one period parallelogram are $(1,1)$, $(1,4)$ and $(4,1)$.
Thus $\tau(a)=1/3$ for all four values, but none is shared CM.
\end{remarknote}

\subsection{Outline of the proof}\label{subsec:outline}

To prove Theorem~\ref{thm:main}, we may assume that $g$ is not a M\"obius transformation of $f$.
Following Sauer~\cite[proofs of Lemma~9.2 and Theorem~9.3, pp.~198--199]{Sauer}, we study limits of $g\circ Z_n$, where the $Z_n$ are inverse branches of $f$ on a fixed disk.
The limit may depend on the choice of branches.

\textbf{Step 1} (Sections~\ref{sec:preliminary}--\ref{sec:islands}).
By Lemma~\ref{lem:onesimple} and the estimate for large multiplicities in the proof of Proposition~\ref{prop:model-limits},
  we can choose a shared value $a$ and an integer $k>1$ so that, after interchanging $f$ and $g$ if necessary,
  the reduced counting function of the common $a$-points of multiplicities $(1,k)$ is not $o(T(r,f))$.
By Ahlfors's island theorem and the hyperbolic area estimate in Lemma~\ref{lem:area},
  we can choose $Z_n$ with $Z_n(a)$ among these points so that $g\circ Z_n$ converges locally uniformly to a function $B_0$ fixing $a$ with local degree $k$.

\textbf{Step 2} (Section~\ref{sec:correspondence}).
Every nonconstant limit $B$ obtained as in Lemma~\ref{lem:branch-lift} preserves hyperbolic length away from the four shared values.
We use the geometry of the four-punctured sphere to prove that $B$ has only finitely many branches.
On the compactification of its Riemann surface, $w$ and $B(w)$ are meromorphic and hence algebraically dependent.
The local degree $k$ of $B_0$ at $a$ allows us to identify the possible sets of shared values up to a M\"obius transformation
  and the corresponding equations for $(w,B(w))$ in Corollary~\ref{cor:models}.

\textbf{Step 3} (Sections~\ref{sec:counts}--\ref{sec:proof}).
It remains to show that $f$ and $g$ themselves satisfy one of these equations.
We first count the univalent islands $U$ of $f$ for which $g\circ(f|_U)^{-1}$ approximates a given algebraic branch.
Let $P$ be the product of the polynomials listed for the normalized set of shared values, excluding $X-Y$.
We clear denominators in $P(f,g)$ to obtain an entire function.
We use the multiplicities of $f$ and $g$ to estimate the contribution of the shared points to its zero counting function.
For the zeros away from the shared points, we use Rouch\'e's theorem on the islands.
If $P(f,g)\not\equiv0$, the resulting lower bound contradicts the upper bound from Jensen's formula.
We conclude with the proofs of the corollaries.

\subsection{Use of AI tools}

The authors used ChatGPT~5, ChatGPT~6, and Gemini~4 for translation,
language polishing, and \LaTeX{} typesetting. They also consulted
ChatGPT on the use of Fuchsian groups in the proof of
Lemma~\ref{lem:finite-branch-cover}. In particular, ChatGPT helped
them describe cusps as orbits of parabolic fixed points and
express the stabilizer of each such point as a group of integer
translations in normalized coordinates. The authors take full
responsibility for the content of this paper.

\section{Preliminary estimates}\label{sec:preliminary}

\subsection{Counting shared points}\label{subsec:points}

We write $\ord_p u$ for the order of $u$ at $p$ (negative at a pole) and $e_u(p)$ for the \emph{local degree} of $u$ at $p$~\cite{Forster}.

We use the standard Nevanlinna notation~\cite[Sections~1.2--1.3, pp.~4--8]{Hayman}.
The functions $m(r,u)$ and $T(r,u)$ denote the proximity function and characteristic of $u$.
For $a\in\widehat{\C}$, $n(r,a;u)$ counts the $a$-points of $u$ in $|z|<r$ with multiplicity, and $\bar n(r,a;u)$ counts each point once.
We denote the corresponding integrated counts by $N(r,a;u)$ and $\bN(r,a;u)$, taking $1$ as the lower limit of integration.
We abbreviate $N(r,\infty;u)$ to $N(r,u)$.

If $f$ and $g$ share the values in $A$ IM, put $E=f^{-1}(A)=g^{-1}(A)$.
For $S\subseteq E$, let $\bN(r,S)$ denote its reduced counting function.
Write $\bN(r,a)=\bN(r,a;f)=\bN(r,a;g)$ for $a\in A$ and $D_A(r)=\sum_{a\in A}\bN(r,a)=\bN(r,E)$.
For positive integers $m,n$, put $E_{m,n}=\{p\in E:(e_f(p),e_g(p))=(m,n)\}$.
Unless otherwise stated, asymptotic estimates hold outside a set of radii of finite linear measure.

The following lemma follows from Nevanlinna's four-value estimates~\cite[Section~1, $(N_a)$ and $(N_b)$]{SteinSurvey} and part $(R_f)$ of Steinmetz's Key Lemma~\cite[Section~4]{SteinSurvey}.

\begin{lemma}\label{lem:fourcount}
Let $f$ and $g$ be transcendental meromorphic functions in $\C$ sharing four distinct values IM, and let $A$ be the set of these values.
If $g$ is not a M\"obius transformation of $f$, then
\begin{equation}\label{eq:fourcount}
  \begin{aligned}
    T(r,g)           &= T(r,f)+o(T(r,f)),\\
    D_A(r)           &= 2T(r,f)+o(T(r,f)),\\
    3\bN(r,E_{1,1})  &\le 2D_A(r)+o(T(r,f)).
  \end{aligned}
\end{equation}
\end{lemma}

Let $E_1$ consist of the shared points that are simple for exactly one of the two functions, and $E_{\ge2}$ of those that are multiple for both.
Then $E_{1,1}$, $E_1$ and $E_{\ge2}$ partition $E$.
We also write $E_{\ne}=\{p\in E:e_f(p)\ne e_g(p)\}$, so $E_1\subseteq E_{\ne}$.

We retain the hypotheses of Lemma~\ref{lem:fourcount} throughout this section.
To estimate $\bN(r,E_{\ge2})$, make a common M\"obius change of coordinates so that $\infty\in A$,
  put $Q_0(w)=\prod_{a\in A\setminus\{\infty\}}(w-a)$, and consider the auxiliary function of Mues~\cite{Mues},
\begin{equation}\label{eq:mues}
  \Psi=\frac{f'g'(f-g)^2}{Q_0(f)Q_0(g)}.
\end{equation}
It is entire, is not identically zero, and satisfies $T(r,\Psi)=O(L(r))$~\cite[Section~2]{SteinSurvey}, where
$$
  L=L(r)=1+\log^+\!\bigl(1+T(r,f)+T(r,g)\bigr)+\log r.
$$
Since $f$ is transcendental, the first relation in \eqref{eq:fourcount} gives $L(r)=o(T(r,f))$.
Every point of $E_{\ge2}$ is a zero of $\Psi$.

\begin{lemma}\label{lem:onesimple}
Under the hypotheses of Lemma~\ref{lem:fourcount}, the reduced counting functions of $E_{\ge2}$ and $E_1$ satisfy
\begin{equation}\label{eq:onesimple}
  \bN(r,E_{\ge2})=O(L(r)),\qquad \bN(r,E_1)\ge\tfrac23 T(r,f)+o(T(r,f)).
\end{equation}
\end{lemma}

\begin{proof}
At a shared finite value, if the local degrees of $f,g$ at $p$ are $m,n$, formula \eqref{eq:mues} gives
$$
  \ord_p\Psi=2\ord_p(f-g)-2\ge 2\min(m,n)-2.
$$
At a shared pole $p$, take $M(w)=1/(w-b)$ with $b\in A\setminus\{\infty\}$.
Let $\widetilde\Psi$ denote \eqref{eq:mues} for $M\circ f,M\circ g$ and $M(A)$.
Since $M(\infty)=0$ and $Q_0'(b)\ne0$, we obtain
$$
  \widetilde\Psi=Q_0'(b)^2\Psi,\qquad \ord_p\Psi=\ord_p\widetilde\Psi\ge 2\min(m,n)-2.
$$
Hence $\bN(r,E_{\ge2})\le\tfrac12 N(r,0;\Psi)=O(L(r))$.
Using the partition of $E$ and \eqref{eq:fourcount}, we obtain
$$
  \begin{aligned}
    \bN(r,E_1) &=D_A(r)-\bN(r,E_{1,1})-\bN(r,E_{\ge2})\\
    &\ge\tfrac13 D_A(r)+o(T(r,f)) =\tfrac23 T(r,f)+o(T(r,f)).
  \end{aligned}
$$
\end{proof}

\subsection{Comparison of hyperbolic areas}\label{subsec:areas}

We assume that $z$ is the coordinate on $\C$ and $w$ is the affine coordinate on $\widehat{\C}$.
Each $u\in\{f,g\}$ is holomorphic on $\C\setminus E$ with values in $\widehat{\C}\setminus A$, where $E=f^{-1}(A)=g^{-1}(A)$.

Let $\HH=\{u\in\C:\Im u>0\}$ be the upper half-plane.
By the uniformization theorem~\cite{Forster,Katok}, there exists a holomorphic universal covering map $\pi_A\colon\HH\to\widehat{\C}\setminus A$.
A \emph{local inverse} of the covering map $\pi_A$ on a disk $D\subset\widehat{\C}\setminus A$ is a holomorphic map $\varphi\colon D\to\HH$ such that $\pi_A\circ\varphi=\mathrm{id}_D$.
We assume that $\tau$ is such a local inverse.
For any other local inverse $\widetilde{\tau}$ on $D$, there exists an automorphism $T$ of $\HH$ such that $\widetilde{\tau}=T\circ\tau$.
We set
$$
  \rho(w)=\rho_A(w)=\frac{|\tau'(w)|}{\Im\tau(w)}.
$$
For every $\zeta\in\HH$, we have $\Im T(\zeta)=|T'(\zeta)|\Im\zeta$.
Thus $\rho_A(w)$ does not depend on the choice of $\tau$.
We denote the length and area elements of the hyperbolic metric on $\widehat{\C}\setminus A$ by $\rho(w)|\mathrm{d}w|$ and $\mu=\rho(w)^2\dd A_w$, respectively, where $\dd A_w$ denotes Euclidean area.

By the Cauchy--Riemann equations, $b=\Im\tau$ satisfies $b_x^2+b_y^2=|\tau'|^2$, where $w=x+iy$.
Since both $\log|\tau'|$ and $b$ are harmonic, we obtain
$$
  \Delta_w\log\rho=-\Delta_w\log b =\frac{b_x^2+b_y^2}{b^2}=\rho^2,
$$
where $\Delta_w$ denotes the Euclidean Laplace operator.

For $r\geq1$, let
$$
  M_r(h)=\frac{1}{2\pi}\int_0^{2\pi}h(re^{i\theta})\,\mathrm{d}\theta
$$
denote the angular mean of $h$ on $|z|=r$.
For a nonnegative measurable function $h$, we also write $m(r,h)=M_r(\log^+h)$.
For a locally integrable area form $\alpha$ on $\C$, write
$$
  J_r(\alpha)=\int_1^r\left(\int_{|z|<t}\alpha\right)\frac{\dd t}{t}.
$$
Let $[w,a]$ denote the chordal distance on $\widehat{\C}$, normalized by $[0,\infty]=1$~\cite[Section~2]{EremenkoAhlfors}, and set
$$
  H(w)=1+\sum_{a\in A}\log\frac{1}{[w,a]}.
$$
On $\C\setminus E$, the hyperbolic length element pulls back under $u$ to $\lambda_u(z)|\mathrm dz|$, where $\lambda_u(z)=\rho(u(z))|u'(z)|$.
The corresponding hyperbolic area element, denoted by $u^*\mu$, is given by $u^*\mu=\lambda_u(z)^2\dd A_z.$

By the conformal invariance of the hyperbolic metric, replacing $(f,g,A)$ by $(S\circ f,S\circ g,S(A))$ for a M\"obius transformation $S$ leaves $\lambda_f$ and $\lambda_g$ unchanged.
Since $T(r,S\circ u)=T(r,u)+O(1)$ for $u=f,g$, we may assume that $\infty\in A$ in the proof of Lemma~\ref{lem:area}.

In Proposition~\ref{prop:branch-limit} we will need inverse branches of $f$ whose images $U_n$ satisfy $\int_{U_n}|\lambda_f^2-\lambda_g^2|\dd A_z\to0$.
As a first step, we use the identity $\Delta_w\log\rho=\rho^2$ to bound $J_r\bigl(|\lambda_f^2-\lambda_g^2|\dd A_z\bigr)$.

\begin{lemma}\label{lem:area}
Under the hypotheses of Lemma~\ref{lem:fourcount}, there exist a constant $C>0$ and a set $\mathcal E\subset[1,\infty)$ of finite linear measure such that
\begin{equation}\label{eq:absarea}
  J_r\bigl(|\lambda_f^2-\lambda_g^2|\dd A_z\bigr)\le C L(r) \qquad (r\in[1,\infty)\setminus\mathcal E).
\end{equation}
\end{lemma}

\begin{proof}
Let $\mathcal C$ be the set of critical points of $f$ or $g$.
On $\C\setminus(E\cup\mathcal C)$, put $v=\log(\lambda_g/\lambda_f)$.
Since $\log|u'|$ is harmonic there for $u=f,g$, we have
$$
  \Delta_z\log\lambda_u =((\Delta_w\log\rho)\circ u)|u'|^2=\lambda_u^2 \qquad (u=f,g).
$$
Thus $\Delta_z v=\lambda_g^2-\lambda_f^2$ and $v\,\Delta_z v\ge0$.

Fix $a\in A$.
Following Wolpert~\cite[Section~1, pp.~423--424]{Wolpert}, we choose a local coordinate $q=q_a$ centered at $a$
  (see~\cite[Remark~1.7(c)]{Forster} for the definition) and normalize the upper half-plane coordinate so that, for some $Y>0$,
$$
  q(\pi_A(u))=e^{2\pi i u}\qquad (\Im u>Y).
$$
On any simply connected subdomain of $0<|q(w)|<e^{-2\pi Y}$, choose a branch of $\log q(w)$.
Then $\tau(w)=(2\pi i)^{-1}\log q(w)$ is a local inverse of $\pi_A$.
Since $\dd q/q=2\pi i\dd\tau$ and $\log(1/|q|)=2\pi\Im\tau$, we obtain
\begin{equation}\label{eq:hyperbolic-cusp}
  \rho(w)|\mathrm dw|=\frac{|\mathrm dq|}{|q|\log(1/|q|)}.
\end{equation}

Now let $p\in E$ and set $a=f(p)=g(p)$.
Put $q=q_a$.
For $u\in\{f,g\}$, the function $q\circ u$ has a zero of order $m=e_u(p)$ at $p$.
The pullback of this length element by $u$ is, as $z\to p$,
$$
  \lambda_u(z) =\frac{|(q\circ u)'/(q\circ u)|}{\log(1/|q\circ u|)} \sim\frac{m/|z-p|}{m\log(1/|z-p|)} =\frac{1}{|z-p|\log(1/|z-p|)}.
$$
As $z\to p$, we have $\lambda_g(z)/\lambda_f(z)\to1$ and hence $v(z)\to0$.

Let $p\notin E$ be a critical point of $f$ or $g$.
Since $f(p),g(p)\notin A$, it follows from the definition of $\rho$ that $\rho$ is smooth and strictly positive near both points.
Moreover, $\ord_p u'=e_u(p)-1$.
Hence
$$
  v(z)=(e_g(p)-e_f(p))\log|z-p|+h_p(z),
$$
where $h_p$ is a smooth real-valued function in a neighborhood of $p$.
Let $k_p=|e_g(p)-e_f(p)|$ and define
$$
  n_{\mathrm{crit}}(t)=\sum_{\substack{p\in\mathcal C\setminus E\\ |p|<t}}k_p, \qquad
  N_{\mathrm{crit}}(r)=\int_1^r
  \frac{n_{\mathrm{crit}}(t)}{t}\,\dd t.
$$

Wherever $v\ne0$, we have $\Delta_z|v|=|\Delta_z v|=|\lambda_g^2-\lambda_f^2|\ge0$.
If $v(z_0)=0$, then for all sufficiently small $t>0$,
$$
  |v(z_0)|=0\leq\frac{1}{2\pi}\int_0^{2\pi} |v(z_0+te^{i\theta})|\,\dd\theta.
$$
Thus $|v|$ is subharmonic on $\C\setminus(E\cup\mathcal C)$.
Fix $R>r$ and put
$$
  W=|v|+\sum_{\substack{p\in\mathcal C\setminus E\\ |p|<R,\ k_p>0}}k_p\log|z-p|.
$$
Let $p\in E\cup\mathcal C$ with $|p|<R$.
If $p\in E$, then $v(z)\to0$ as $z\to p$.
Since each logarithmic term in the sum is harmonic near $p$, $W$ is bounded near $p$.

If $p\in \mathcal C\setminus E$, the local expansion of $v$ gives $|v(z)|=-k_p\log|z-p|+O(1)$ as $z\to p$.
Hence
$$
  W(z)=|v(z)|+k_p\log|z-p|+O(1)=O(1).
$$
Thus $W$ is bounded near each point of $E\cup\mathcal C$ in $|z|<R$.
By the removable singularity theorem for subharmonic functions, $W$ extends subharmonically to the entire disk $|z|<R$.

Let $\nu_W=(2\pi)^{-1}\Delta_z W$ be its Riesz measure (see Bishop~\cite[\S6.1, p.~141]{Bishop}).
Let $D\subset\{z\in\C:|z|<R\}$ be any disk satisfying
$$
  D\cap(E\cup\mathcal C)=\varnothing,\qquad v(z)\ne0\quad(z\in D).
$$
Then each logarithmic term in $W$ is harmonic on $D$.
Since $v$ is continuous and $D$ is connected, either $v>0$ or $v<0$ throughout $D$.
Hence
$$
  \dd\nu_W =\frac{\Delta_z|v|}{2\pi}\dd A_z =\frac{\operatorname{sgn}(v)\,\Delta_z v}{2\pi}\dd A_z =\frac{|\lambda_g^2-\lambda_f^2|}{2\pi}\dd A_z.
$$
By the definition of $v$, we have $\lambda_f=\lambda_g$ wherever $v=0$.
Moreover, $E\cup\mathcal C$ is discrete and hence has Lebesgue measure zero.
Since $\nu_W\ge0$, Jensen's formula for subharmonic functions~\cite[Lemma~6.1.10]{Bishop} gives
$$
  \frac{1}{2\pi}J_r\bigl(|\lambda_g^2-\lambda_f^2|\dd A_z\bigr) \le \int_1^r\left(\int_{|z|<t}\dd\nu_W(z)\right)\frac{\dd t}{t} = M_r(W)-M_1(W).
$$
For each logarithm in $W$, the identity $M_t(\log|z-p|)=\log\max\{t,|p|\}$ gives
$$
  M_r(\log|z-p|)-M_1(\log|z-p|) =
  \begin{cases}
    \log r,       & |p|<1,\\
    \log(r/|p|),  & 1\le |p|<r,\\
    0,            & |p|\ge r.
  \end{cases}
$$
We multiply the above identity by $k_p$ and sum over all $p$ in the definition of $W$.
By the definition of $N_{\mathrm{crit}}(r)$, we obtain
\begin{equation}\label{eq:area-jensen}
  \frac{1}{2\pi}J_r\bigl(|\lambda_g^2-\lambda_f^2|\dd A_z\bigr) \le M_r(|v|)-M_1(|v|)+N_{\mathrm{crit}}(r).
\end{equation}

We first estimate $N_{\mathrm{crit}}(r)$.
For each $p\in \mathcal C\setminus E$, we have $f(p),g(p)\notin A$.
Since $\infty\in A$, both values are finite and $Q_0(f(p))Q_0(g(p))\ne0$, where $Q_0$ is defined in Section~\ref{subsec:points}.
From~\eqref{eq:mues}, we obtain
$$
  \ord_p\Psi\ge\ord_p f'+\ord_p g' =e_f(p)+e_g(p)-2\ge |e_g(p)-e_f(p)|=k_p.
$$
Thus, by Nevanlinna's first fundamental theorem and the estimate for $T(r,\Psi)$, we obtain
$$
  N_{\mathrm{crit}}(r)\le N(r,0;\Psi) \le T(r,\Psi)+O(1)=O(L(r)).
$$

To bound $M_r(|v|)$, it suffices to show that $m(r,\lambda_u)=O(L(r))$ and $m(r,1/\lambda_u)=O(L(r))$.
Let $a\in A\setminus\{\infty\}$.
From~\eqref{eq:hyperbolic-cusp} and the definition of $H$, we obtain
$$
  \rho(w)\sim\frac{1}{|w-a|\log(1/|w-a|)},\qquad H(w)=\log\frac{1}{|w-a|}+O(1)\qquad (w\to a).
$$
When $a=\infty$, the local coordinate $1/w$ gives
$$
  \rho(w)\sim\frac{1}{|w|\log|w|},\qquad H(w)\sim\log|w|\qquad (w\to\infty).
$$
Since $Q_0$ has a simple zero at each $a\in A\setminus\{\infty\}$ and has degree three, the preceding asymptotic formulas give the following estimates near each point of $A$.
By compactness of the complement of these neighborhoods in $\widehat{\C}$, there exist constants $C,c>0$ such that, for all $w\in\widehat{\C}\setminus A$,
\begin{gather}
  \rho(w)\le C\sum_{a\in A\setminus\{\infty\}}\frac{1}{|w-a|}, \label{eq:rho-upper}\\
  |Q_0(w)|\rho(w)\ge c\,\frac{1+|w|^2}{H(w)}. \label{eq:rho-lower}
\end{gather}
By \eqref{eq:rho-upper} with $w=u(z)$, we have
$$
  \lambda_u(z)=\rho(u(z))|u'(z)| \le C\sum_{a\in A\setminus\{\infty\}} \left|\frac{u'(z)}{u(z)-a}\right|.
$$
The logarithmic derivative lemma~\cite[Chapter~1]{Hayman} therefore gives $m(r,\lambda_u)=O(L(r))$.

To estimate $m(r,1/\lambda_u)$, we first apply Nevanlinna's first fundamental theorem in chordal form~\cite[Section~2, formula~(2.5)]{EremenkoAhlfors} to obtain
$$
  M_r(H(u))\le 1+4T(r,u)+O(1).
$$
Thus Jensen's inequality gives
\begin{equation}\label{eq:mean-H}
  M_r(\log H(u))\le\log M_r(H(u))=O\bigl(1+\log^+T(r,u)\bigr).
\end{equation}
From \eqref{eq:mues} and \eqref{eq:rho-lower}, we have
$$
  \frac{|\Psi|}{\lambda_f\lambda_g} =\frac{|f-g|^2}{|Q_0(f)|\rho(f)\,|Q_0(g)|\rho(g)} \le C H(f)H(g)[f,g]^2\le C H(f)H(g).
$$
Since $m(r,1/\Psi)\le T(r,\Psi)+O(1)=O(L(r))$, we have $m(r,1/(\lambda_f\lambda_g))=O(L(r))$ from \eqref{eq:mean-H}.
Since $1/\lambda_f=\lambda_g/(\lambda_f\lambda_g)$, we obtain $m(r,1/\lambda_f)=O(L(r))$.
Similarly, $m(r,1/\lambda_g)=O(L(r))$.
Hence
$$
  M_r(|v|)\le\sum_{u=f,g}\bigl(m(r,\lambda_u)+m(r,1/\lambda_u)\bigr) =O(L(r)).
$$
Substituting the two bounds into \eqref{eq:area-jensen} proves \eqref{eq:absarea}.
\end{proof}

We next show that the hyperbolic area of $\widehat{\C}\setminus A$ is finite.
For each $a\in A$, let $q=q_a$ be the local coordinate in \eqref{eq:hyperbolic-cusp}.
For sufficiently small $s>0$, we have
$$
  \int_{0<|q|<s}\mu =2\pi\int_0^s\frac{\dd t}{t\log^2(1/t)} =\frac{2\pi}{\log(1/s)}<\infty.
$$
Since the complement of these neighborhoods is compact, we have
$$
  0<\int_{\widehat{\C}\setminus A}\mu<\infty.
$$

To compute the area, write $w=w(q)$ near each puncture.
Then
$$
  \log\rho(w(q))=-\log|w'(q)|-\log|q|-\log\log(1/|q|).
$$
At a finite puncture $w'(0)\ne0$, whereas at infinity $w'$ has a double pole.
Remove the coordinate disks $|q|<s$ about the four punctures.
On each boundary circle $q=se^{i\theta}$ the outward normal derivative of $\log\rho$ times arc length is $-s\,\partial_s\log\rho(w(q))\dd\theta$.
Thus the boundary integral tends to $2\pi$ at each finite puncture and to $-2\pi$ at infinity.
Since $\Delta_w\log\rho=\rho^2$, Green's formula gives
$$
  \int_{\widehat{\C}\setminus A}\mu=3\cdot 2\pi-2\pi=4\pi.
$$

\section{Islands and continuation of inverse branches}\label{sec:islands}

Throughout Sections~\ref{sec:islands}--\ref{sec:counts}, assume that $f$ and $g$ share the four distinct values in $A$ IM and that $g$ is not a M\"obius transformation of $f$.
We assume $\infty\in A$ except during a change of coordinates in the proof of Lemma~\ref{lem:cusp-multipliers}.

A \emph{Jordan disk} $D$ is a component of the complement of a simple closed curve on $\widehat{\C}$.
It is \emph{ordinary} if $\overline D\cap A=\varnothing$.
An \emph{island} of $f$ over any Jordan disk $D$ is a bounded component $U$ of $f^{-1}(D)$~\cite[Section~2]{Sauer}.
The map $f|_U\colon U\to D$ is \emph{proper}, meaning that inverse images of compact subsets of $D$ are compact in $U$.
Its \emph{degree} is the number of preimages of any point of $D$, counted with multiplicity.
A \emph{univalent island} has degree one, so $f|_U$ has a holomorphic inverse on $D$.
At radius $t$, an island is \emph{complete} if $\overline U\subset\{|z|<t\}$.

Let $n(t,D)$ denote the number of islands over $D$ that are complete at radius $t$.
We define
$$
  I(r,D)=\int_1^r n(t,D)\,\frac{\dd t}{t} \qquad (r\ge1).
$$
For any subfamily $\mathcal F$ of the islands over $D$, let $n(t,\mathcal F)$ and $I(r,\mathcal F)$ denote the corresponding quantities.
In particular, for the family of all univalent islands over $D$, we write $n_1(t,D)$ and $I_1(r,D)$, respectively.

Suppose that one of $f$ and $g$ is rational.
Since $f$ and $g$ share the four values in $A$ IM, each $a\in A$ has only finitely many preimages under both functions.
From the great Picard theorem at infinity, the other function is also rational.
The four-value uniqueness theorem for rational functions~\cite[p.~421]{AdamsStraus} then gives $f\equiv g$, a contradiction.
Thus both $f$ and $g$ are transcendental meromorphic functions on $\C$.

Let $a\in A$ and let $D_a$ be a fixed disk centered at $a$.
We first consider the simple $a$-points of $f$.
It follows from the inverse function theorem that for each such point $p$, there exists an inverse branch $Z_p$ of $f$ on a neighborhood $V_p$ of $a$ satisfying $Z_p(a)=p$.
But different choices of $p$ may lead to different neighborhoods $V_p$.
To compare the functions $g\circ Z_p$ on $D_a$, we therefore estimate the number of simple $a$-points $p$ for which $Z_p$ extends to the entire disk $D_a$.

\begin{lemma}\label{lem:island-count}
For each shared value $a\in A$, we choose a Jordan disk $D_a$ containing $a$ such that the closures of the four disks are pairwise disjoint.
Let $b_a(t)$ count the distinct $a$-points in $|z|<t$ that do not lie on a complete island over $D_a$ containing exactly one $a$-point.
Then
$$
  \sum_{a\in A}\int_1^r b_a(t)\,\frac{\dd t}{t}=o(T(r,f)).
$$
A complete island whose unique $a$-point is simple is univalent.
\end{lemma}

\begin{proof}
From~\cite[Theorem~2.1]{Sauer}, applied to the four disks $D_a$ with $a\in A$, we obtain
$$
  2T(r,f)\le\sum_{a\in A}I(r,D_a)+o(T(r,f)).
$$
Since $I(r,D_a)\le\bN(r,a;f)$, it follows from \eqref{eq:fourcount} that
$$
  0\le D_A(r)-\sum_{a\in A}I(r,D_a)=o(T(r,f)).
$$

Fix $a\in A$ and $t\ge1$.
Let $\mathcal I_a(t)$ denote the family of complete islands over $D_a$ at radius $t$.
For each $U\in\mathcal I_a(t)$, let $m_U$ denote the number of distinct $a$-points of $f$ in $U$.
Since $f(U)=D_a$, we have $m_U\ge1$.
Let $s_a(t)$ denote the number of distinct $a$-points in $|z|<t$ outside $\bigcup_{U\in\mathcal I_a(t)}U$.
Since the islands in $\mathcal I_a(t)$ are pairwise disjoint, we have
$$
  \bar n(t,a;f)-n(t,D_a) =s_a(t)+\sum_{U\in\mathcal I_a(t)}(m_U-1).
$$
By the definition of $b_a(t)$ and the inequality $m_U\le 2(m_U-1)$ for $m_U\ge2$, we obtain
$$
  b_a(t) =s_a(t)+\sum_{\substack{U\in\mathcal I_a(t)\\m_U\ge2}}m_U \le 2\bigl(\bar n(t,a;f)-n(t,D_a)\bigr).
$$
We sum over $a\in A$ and integrate from $1$ to $r$ to obtain
$$
  \sum_{a\in A}\int_1^r b_a(t)\,\frac{\dd t}{t} \le 2\left(D_A(r)-\sum_{a\in A}I(r,D_a)\right) =o(T(r,f)).
$$
Finally, if the unique $a$-point of an island $U$ is simple, then $\deg(f|_U)=1$, so $U$ is univalent.
\end{proof}

Fix a Jordan disk $D$ and let $\mathcal F$ be any subfamily of the univalent islands of $f$ over $D$.
For each $U\in\mathcal F$, let $Z_U=(f|_U)^{-1}\colon D\to U$.
Following Sauer~\cite[proof of Lemma~9.2, p.~198]{Sauer}, we consider the maps $g\circ Z_n$ on $D$, where $Z_n=Z_{U_n}$ for a sequence $(U_n)$ in $\mathcal F$.
By IM sharing, $g\circ Z_U$ omits $A$ if $D$ is ordinary.
If $D\cap A=\{a\}$, then $g\circ Z_U$ omits the other three values and takes the value $a$ only at $w=a$.
In either case, the functions $g\circ Z_U$ form a normal family by Montel's theorem~\cite{Ahlfors,SteinBook}.
Thus each sequence admits a subsequence converging uniformly on compact subsets in the chordal metric to a meromorphic map or a constant in $\widehat{\C}$.
We next use the area estimate of Lemma~\ref{lem:area} to choose branches $Z_n$ so that the limit of $g\circ Z_n$, if nonconstant, preserves hyperbolic length on $D\setminus A$.

\begin{proposition}\label{prop:branch-limit}
Assume $I(r,\mathcal F)\ne o(T(r,f))$.
In each case below there exist $U_n\in\mathcal F$ such that $g\circ Z_{U_n}\to B$ locally uniformly on $D$ in the chordal metric.
\begin{enumerate}
  \item\label{it:ordinary}
    If $\overline D\cap A=\varnothing$, then $B$ is nonconstant or $B\equiv a$ for some $a\in A$.
  \item\label{it:marked}
    If $D\cap A=\{a\}$ and there is a $k\ge1$ such that $e_g(Z_U(a))=k$ for every $U\in\mathcal F$, then $B$ is nonconstant, $B(a)=a$, and $e_B(a)=k$.
\end{enumerate}
Moreover, when $B$ is nonconstant, we have $B(D\setminus A)\subset \widehat{\C}\setminus A$ and
\begin{equation}\label{eq:branch-isometry}
  \rho(B(w))\,|B'(w)|=\rho(w) \qquad (w\in D\setminus A).
\end{equation}
\end{proposition}

\begin{proof}
For each $U\in\mathcal F$, put
$$
  \delta(U)=\int_U |\lambda_g^2-\lambda_f^2|\dd A_z.
$$
Fix $\eta>0$ and put $\mathcal F_\eta=\{U\in\mathcal F:\delta(U)\ge\eta\}$.
Since the islands over $D$ are pairwise disjoint, we have
$$
  \eta\,n(t,\mathcal F_\eta) \le\sum_{\substack{U\in\mathcal F_\eta\\ \overline U\subset\{|z|<t\}}}\delta(U)
    \le\int_{|z|<t}|\lambda_g^2-\lambda_f^2|\,\dd A_z.
$$
We integrate the above inequality from $1$ to $r$ with respect to $\dd t/t$ and apply \eqref{eq:absarea} to obtain
\begin{equation}\label{eq:large-island-area}
  I(r,\mathcal F_\eta) \le \frac{1}{\eta}J_r\bigl(|\lambda_g^2-\lambda_f^2|\dd A_z\bigr) =o(T(r,f)).
\end{equation}
Since $I(r,\mathcal F)$ is not $o(T(r,f))$, we may choose $U_n\in\mathcal F$ with $\delta(U_n)<1/n$.
Put $B_n=g\circ Z_n$.
From Montel's theorem, a subsequence of $B_n$ converges locally uniformly on $D$ in the chordal metric to a map $B$.

Since $f\circ Z_n=\mathrm{id}_D$ and $g\circ Z_n=B_n$, the change of variables $z=Z_n(w)$ in the integral for $\delta(U_n)$ gives
\begin{equation}\label{eq:branch-area-limit}
  \int_{D\setminus A} \left|\rho(B_n(w))^2|B_n'(w)|^2-\rho(w)^2\right|\dd A_w =\delta(U_n)\longrightarrow0.
\end{equation}
If $B$ is nonconstant, Hurwitz's theorem~\cite[Theorem~2, p.~178]{Ahlfors} gives $B(D\setminus A)\subset\widehat{\C}\setminus A$.
Since $\infty\in A$, both $B_n$ and $B$ are holomorphic on $D\setminus A$.
From Weierstrass's theorem and the continuity of $\rho$, we have
$$
  \rho(B_n)|B_n'|\longrightarrow\rho(B)|B'|
$$
uniformly on compact subsets of $D\setminus A$.
It follows from \eqref{eq:branch-area-limit} that
$$
  \rho(B(w))\,|B'(w)|=\rho(w) \qquad (w\in D\setminus A).
$$

We now prove \ref{it:ordinary}, where $\overline D\subset \widehat{\C}\setminus A$.
It remains to consider a constant limit $B\equiv b$.
If $b\notin A$, then $\rho(B_n)\to\rho(b)<\infty$ and $B_n'\to0$ locally uniformly on $D$.
This contradicts \eqref{eq:branch-area-limit}, since $\rho$ is positive on $D$.
Hence $b\in A$, proving \ref{it:ordinary}.

We turn to \ref{it:marked}, where $D\cap A=\{a\}$.
Let $q=q_a$ be the local coordinate at $a$ in \eqref{eq:hyperbolic-cusp} of Section~\ref{sec:preliminary}.
Since $B_n(a)=a$ for every $n$, we have $B(a)=a$.
By the locally uniform convergence of $B_n$ to $B$, we can choose a neighborhood $V\subset D$ of $a$ so small that $V$, $B(V)$ and $B_n(V)$ lie in the domain of $q$ for all sufficiently large $n$.
We choose $V$ so that $q(V)$ is a disk centered at $0$.
On this disk we write $B_n$ and $B$ for $q\circ B_n\circ q^{-1}$ and $q\circ B\circ q^{-1}$, respectively.
Each $B_n$ has a zero of order $k$ at $0$ and no other zeros in $q(V)$.

Suppose that $B$ is constant.
Then $B_n\to0$ locally uniformly on $q(V)$.
Since $B_n(w)/w^k$ is holomorphic and zero-free on this disk, there exists a holomorphic function $H_n$ such that
$$
  B_n(w)=w^k\exp(-H_n(w)).
$$
By the maximum modulus principle, $B_n(w)/w^k\to0$ uniformly on a smaller disk $D_0=\{w\in\C:|w|<r_0\}$ in the $q$-coordinate.
Thus $\Re H_n\to+\infty$ uniformly on $D_0$.
We choose the branch of the logarithm so that $|\Im H_n(0)|\le\pi$ and put $L_n=\Re H_n(0)$.
Then $L_n\to+\infty$ and $H_n(0)/L_n\to1$.

For sufficiently large $n$, the functions $H_n/L_n$ have positive real part and hence form a normal family by Montel's theorem.
Since $H_n(0)/L_n\to1$, a subsequence converges locally uniformly to a holomorphic function $H_0$ with $H_0(0)=1$ and $\Re H_0\ge0$.
The minimum principle for harmonic functions gives $\Re H_0>0$.

Let $\rho_q$ denote the hyperbolic density in the local coordinate $q$.
By \eqref{eq:hyperbolic-cusp} and the identity $B_n(w)=w^k e^{-H_n(w)}$, we have
$$
  \rho_q(B_n(w))|B_n'(w)| =\frac{|k/w-H_n'(w)|}{\Re H_n(w)-k\log|w|} \longrightarrow \frac{|H_0'(w)|}{\Re H_0(w)}
$$
along the chosen subsequence.
Here we divide the numerator and denominator by $L_n$.
Since $H_n'/L_n\to H_0'$ locally uniformly, $L_n\to+\infty$ and $\Re H_0>0$, the convergence is uniform on compact subsets of $D_0\setminus\{0\}$.

Let $K\subset D_0\setminus\{0\}$ be any closed disk.
Since the convergence is uniform on $K$, we may interchange the limit and the integral.
Thus, by \eqref{eq:branch-area-limit} in the local coordinate $q$, we obtain
$$
  \int_K\left|\frac{|H_0'(w)|^2}{(\Re H_0(w))^2}-\rho_q(w)^2\right| \dd A_w=0.
$$
By continuity, $|H_0'|/\Re H_0=\rho_q$ on $D_0\setminus\{0\}$.
Since $H_0(0)=1$, the left-hand side is bounded near $0$.
This contradicts $\rho_q(w)=1/(|w|\log(1/|w|))\to+\infty$ as $w\to0$.

Thus $B$ is nonconstant and the identity~\eqref{eq:branch-isometry} holds on $D\setminus\{a\}$.
In the local coordinate $q$, choose $\varepsilon>0$ so small that $0$ is the only zero of $B$ in $|w|\le\varepsilon$.
Since $B_n\to B$ uniformly on $|w|=\varepsilon$, we have
$$
  |B_n(w)-B(w)|<|B(w)|\qquad (|w|=\varepsilon)
$$
for all sufficiently large $n$.
By Rouch\'e's theorem, $B$ and $B_n$ have the same number of zeros in $|w|<\varepsilon$, counted with multiplicity.
Since $B_n$ has a zero of order $k$ at $0$ and no other zeros in this disk, we conclude that $e_B(a)=k$.
This proves \ref{it:marked}.
The argument also applies with $f$ and $g$ interchanged.
\end{proof}

The hyperbolic length element on $\HH$ is $|\mathrm du|/\Im u$.
The orientation-preserving isometries of $\HH$ form the group $\PSL(\R)=\mathrm{SL}_2(\R)/\{\pm I\}$,
  where $\mathrm{SL}_2(\R)$ consists of real matrices of determinant one and $I$ is the identity matrix.
The class of $\left(\begin{smallmatrix}a&b\\c&d\end{smallmatrix}\right)$ acts by $u\mapsto(au+b)/(cu+d)$~\cite{Katok}.
Choose a holomorphic universal covering $\pi_A\colon\HH\to\widehat{\C}\setminus A$.
Its \emph{deck group} is
$$
  \Gamma=\{\gamma\in\PSL(\R):\pi_A\circ\gamma=\pi_A\}.
$$
For $w_0\in\widehat{\C}\setminus A$, choose a \emph{lift} $u_0\in\HH$ with $\pi_A(u_0)=w_0$.
The fiber over $w_0$ equals the $\Gamma$-orbit of $u_0$~\cite[Chapter~1]{Forster}, so that
$$
  \pi_A^{-1}(w_0)=\{u\in\HH:\pi_A(u)=w_0\} =\{\gamma(u_0):\gamma\in\Gamma\}=\Gamma\cdot u_0.
$$
A \emph{local lift} of a map $h$ is a map $\widetilde h$ on a neighborhood such that $\pi_A\circ\widetilde h=h$ there.

By \eqref{eq:branch-isometry}, a nonconstant limit function $B$ preserves hyperbolic length on $D\setminus A$.
We now show that $B\circ\pi_A$ extends holomorphically from any component of $\pi_A^{-1}(D\setminus A)$ to all of $\HH$.

\begin{lemma}\label{lem:branch-lift}
The branches in Proposition~\ref{prop:branch-limit} may be chosen so that their limit $B$, if nonconstant, has the following property.
For each component $\widetilde D$ of $\pi_A^{-1}(D\setminus A)$, there exists $M\in\PSL(\R)$ such that the map $\pi_A\circ M\colon\HH\to\widehat{\C}\setminus A$ satisfies
$$
  B(\pi_A(u))=\pi_A(Mu)\qquad(u\in\widetilde D).
$$
Moreover, if $M\notin\Gamma$, then
\begin{equation}\label{eq:noell}
  \pi_A(Mu)\ne\pi_A(u) \qquad \text{for every }u\in\HH.
\end{equation}
\end{lemma}

\begin{proof}
Fix $u_0\in\pi_A^{-1}(D\setminus A)$ and let $\widetilde D$ be its component.
For any nonconstant limit $B$ in Proposition~\ref{prop:branch-limit}, let $h$ be a local lift of $B\circ\pi_A$ near $u_0$, that is, $\pi_A\circ h=B\circ\pi_A$.
Since $\pi_A$ is a local isometry, it follows from \eqref{eq:branch-isometry} that for $u$ near $u_0$,
\begin{equation}\label{eq:lift-isometry}
  \frac{|h'(u)|}{\Im h(u)}=\frac{1}{\Im u}.
\end{equation}
The hyperbolic length element on the unit disk is $2|\dd z|/(1-|z|^2)$.
For $a\in\HH$, the M\"obius transformation $C_a(u)=(u-a)/(u-\bar a)$ maps $\HH$ onto the unit disk and satisfies
$$
  \frac{2|C_a'(u)|}{1-|C_a(u)|^2}=\frac{1}{\Im u} \qquad (u\in\HH).
$$
Set $z=C_{u_0}(u)$ and $R=C_{h(u_0)}\circ h\circ C_{u_0}^{-1}$.
Then $R(0)=0$.
It follows from \eqref{eq:lift-isometry} that for $z$ near $0$,
$$
  \frac{2|R'(z)|}{1-|R(z)|^2}=\frac{2}{1-|z|^2}.
$$
Equivalently,
$$
  |R'(z)|^2(1-z\bar z)^2=(1-R(z)\overline{R(z)})^2.
$$
Since $R(0)=0$, write $R(z)=\sum_{n=1}^{\infty}a_nz^n$ near $0$.
We compare the coefficients of $z^m\bar z^0$ on both sides for each $m\ge0$ and obtain
$$
  |a_1|^2=1,\qquad na_n\overline{a_1}=0\quad(n\ge2).
$$
Thus $R(z)=a_1z$ with $|a_1|=1$, and for $u$ near $u_0$ we have
$$
  h(u)=C_{h(u_0)}^{-1}\bigl(a_1C_{u_0}(u)\bigr).
$$
Hence $h$ extends to an automorphism $M\in\PSL(\R)$ of $\HH$.
By the identity theorem, $B\circ\pi_A=\pi_A\circ M$ on $\widetilde D$, so $\pi_A\circ M$ extends $B\circ\pi_A$ from $\widetilde D$ to $\HH$.

We next prove that the inverse branches $Z_n$ can be chosen so that, whenever $B$ is nonconstant,
$$
  \pi_A(Mu_*)=\pi_A(u_*)\ \text{for some }u_*\in\HH \quad\Longrightarrow\quad \pi_A\circ M\equiv\pi_A.
$$
We fix an ordinary disk $V$ (see the definition at the beginning of Section~\ref{sec:islands}).
For each $a\in A$, we choose a disk $D_a$ containing $a$ so that the five disks have pairwise disjoint closures.
Since $I(r,D_a)\le\bN(r,a;f)$ for each $a\in A$, from the five-disk estimate~\cite[Theorem~2.1]{Sauer} and \eqref{eq:fourcount}, we obtain
$$
  3T(r,f)\le I(r,V)+\sum_{a\in A}I(r,D_a)+o(T(r,f)) \le I(r,V)+2T(r,f)+o(T(r,f)).
$$
Fix $y\in V$ and let $\mathcal I_V(t)$ denote the family of complete islands over $V$ at radius $t$.
Since each non-univalent island has degree at least two, we have
$$
  n(t,y;f)\ge \sum_{U\in\mathcal I_V(t)}\deg(f|_U)\ge 2n(t,V)-n_1(t,V).
$$
We integrate both sides with respect to $\dd t/t$ from $1$ to $r$ and apply Nevanlinna's first main theorem to obtain
$$
  2I(r,V)-I_1(r,V)\le N(r,y;f)\le T(r,f)+O(1).
$$
From the preceding estimates and $I_1(r,V)\le\bN(r,y;f)\le N(r,y;f)$, we obtain
\begin{equation}\label{eq:island}
  I_1(r,V)=T(r,f)+o(T(r,f)).
\end{equation}
This estimate shows that there are enough univalent islands over each disk $V$ with $\overline V\cap A=\varnothing$ to continue suitable inverse branches of $f$.

For the analytic continuation beyond $D$, we use finite chains of disks in $\HH$.
Since $\pi_A$ is locally univalent, each point of $\HH$ lies in arbitrarily small Euclidean disks $W$ with $\overline W\subset\HH$ such that $\pi_A$ is univalent on a neighborhood of $\overline W$.
As $\HH$ is path connected and has a countable base, we can choose countably many finite chains $W_0,\ldots,W_m$ of such disks so that the terminal disks $W_m$ cover $\HH$ and each chain satisfies
$$
  u_0\in W_0\subset\widetilde D,\qquad W_{j-1}\cap W_j\ne\varnothing\quad(1\le j\le m).
$$

Fix a chain and put $V_j=\pi_A(W_j)$ for $0\le j\le m$.
Each $V_j$ is an ordinary disk, and $V_0\subset D\setminus A$.
For each $1\le j\le m$, fix a point $y_j\in\pi_A(W_{j-1}\cap W_j)$.

Let $t\ge1$.
For each $U\in\mathcal F$ complete at radius $t$, we restrict $Z_U$ to $V_0$.
At each step, including the first, we exclude any island that meets
$$
  C=\{p\in\C:f(p)=g(p)\notin A\}.
$$
By \eqref{eq:mues}, $C\subset\{p:\Psi(p)=0\}$.
For each branch $Z$ we retain on $V_j$, we have $Z(V_j)\cap C=\varnothing$.
Since $V_j\cap A=\varnothing$, it follows that $g(Z(w))\ne f(Z(w))=w$ for all $w\in V_j$.

Fix $1\le j\le m$.
Let $Z$ denote the branch on $V_{j-1}$ obtained from $Z_U$ along the chain.
If $Z(y_j)$ lies in a complete univalent island $U'$ over $V_j$ with $U'\cap C=\varnothing$, then $(f|_{U'})^{-1}$ agrees with $Z$ near $y_j$ and is an analytic continuation of $Z$ to $V_j$.
Otherwise, we discard $Z_U$ on this chain.

Let $b(t)$ denote the number of branches discarded at step $j$.
The points $Z(y_j)$ lie in $|z|<t$ since we use only complete islands.
They are distinct for distinct $U$ by uniqueness of analytic continuation along the chain in reverse order.
Each complete univalent island over $V_j$ contains exactly one $y_j$-point.
At most $\bar n(t,0;\Psi)$ of these islands meet $C$.
Thus
$$
  b(t)\le\bar n(t,y_j;f)-n_1(t,V_j)+\bar n(t,0;\Psi).
$$
From \eqref{eq:island}, Nevanlinna's first main theorem and $N(r,0;\Psi)=o(T(r,f))$, we obtain
$$
  \int_1^r b(t)\,\frac{\dd t}{t} \le\bN(r,y_j;f)-I_1(r,V_j)+\bN(r,0;\Psi)=o(T(r,f)).
$$

For fixed $n\ge1$, let $b_n(t)$ denote the number of distinct islands $U\in\mathcal F$ complete at radius $t$
  for which $U\cap C\ne\varnothing$, $\delta(U)\ge1/n$, or $Z_U$ is discarded on at least one of the first $n$ chains.
Among the complete islands in $\mathcal F$, at most $\bar n(t,0;\Psi)$ meet $C$.
We sum the preceding estimate over the finitely many steps in these chains and apply \eqref{eq:large-island-area} with $\eta=1/n$ to obtain
$$
  \int_1^r b_n(t)\,\frac{\dd t}{t}=o(T(r,f)).
$$
Since $I(r,\mathcal F)$ is not $o(T(r,f))$, there exists $t_n\ge1$ with $b_n(t_n)<n(t_n,\mathcal F)$.
We can therefore choose $U_n\in\mathcal F$ with $\delta(U_n)<1/n$ such that $Z_n=Z_{U_n}$ admits continuation along each of the first $n$ chains.

As in the proof of Proposition~\ref{prop:branch-limit}, we apply Montel's theorem to choose a subsequence along which $g\circ Z_n\to B$ locally uniformly on $D$ in the chordal metric.
Since $\delta(U_n)\to0$, the conclusions of that proposition hold for $B$.

Suppose that $B$ is nonconstant and let $M\in\PSL(\R)$ be the automorphism obtained above.
Assume that $\pi_A(Mu_*)=\pi_A(u_*)$ for some $u_*\in\HH$.
We choose a chain $W_0,\ldots,W_m$ with $u_*\in W_m$.
By construction, $Z_n$ admits analytic continuation along $V_0,\ldots,V_m$ for all sufficiently large $n$.
For $0\le j\le m$, let $H_{n,j}$ denote the analytic continuation of $g\circ Z_n\circ\pi_A$ along $W_0,\ldots,W_j$.

Since $V_j\cap A=\varnothing$, each $H_{n,j}$ omits $A$ by IM sharing.
We apply Montel's theorem successively on $W_1,\ldots,W_m$ and choose a further subsequence at each step.
Thus, along a common subsequence, $H_{n,j}\to H_j$ locally uniformly on $W_j$ in the chordal metric for $0\le j\le m$.
Since $W_0\subset\widetilde D$, we have $H_0=B\circ\pi_A=\pi_A\circ M$ on $W_0$.
For $1\le j\le m$, we have $H_{n,j-1}=H_{n,j}$ on $W_{j-1}\cap W_j$, so $H_{j-1}=H_j$ there.
By the identity theorem and induction on $j$, we obtain $H_j=\pi_A\circ M$ on each $W_j$.

Since we excluded all islands that meet $C$, the holomorphic functions $H_{n,m}-\pi_A$ have no zeros on $W_m$.
Their limit $\pi_A\circ M-\pi_A$ vanishes at $u_*$.
By Hurwitz's theorem, $\pi_A\circ M=\pi_A$ on $W_m$ and hence on $\HH$ by the identity theorem.
Thus $M\in\Gamma$, which proves \eqref{eq:noell}.

Let $w_0=\pi_A(u_0)$.
By path lifting, each component of $\pi_A^{-1}(D\setminus A)$ meets the fiber $\pi_A^{-1}(w_0)=\{\gamma(u_0):\gamma\in\Gamma\}$.
Thus every other component has the form $\gamma\widetilde D$ for some $\gamma\in\Gamma$.
Since $\pi_A\circ\gamma^{-1}=\pi_A$, we have $B\circ\pi_A=\pi_A\circ M\circ\gamma^{-1}$ on $\gamma\widetilde D$.
If $M\gamma^{-1}\notin\Gamma$, then $M\notin\Gamma$.
From \eqref{eq:noell} at $\gamma^{-1}u$, we obtain $\pi_A(M\gamma^{-1}u)\ne\pi_A(u)$ for every $u\in\HH$.
\end{proof}

\section{Algebraic relations for limit functions\texorpdfstring{\\}{ }on the four-punctured sphere}
\label{sec:correspondence}

\subsection{Algebraicity of limit functions}\label{subsec:algebraicity}

Let $B$ be a nonconstant limit of $g\circ Z_n$ on a Jordan disk $D$, where the inverse branches $Z_n$ of $f$ are chosen as in Lemma~\ref{lem:branch-lift}.

Recall that $\pi_A\colon\HH\to\widehat{\C}\setminus A$ is the universal covering with deck group $\Gamma$.
We write $u$ for the variable in $\HH$.
On a fixed component $\widetilde D$ of $\pi_A^{-1}(D\setminus A)$, Lemma~\ref{lem:branch-lift} gives $M\in\PSL(\R)$ such that
$$
  B(\pi_A(u))=\pi_A(Mu)\qquad(u\in\widetilde D).
$$

A deck transformation $\gamma$ satisfies $\pi_A\circ M\circ\gamma=\pi_A\circ M$ precisely when $M\gamma M^{-1}\in\Gamma$.
Put $\Gamma_M=\Gamma\cap M^{-1}\Gamma M$ and $X_M=\HH/\Gamma_M$.
For $u\in\HH$, we write $[u]=\{\delta(u):\delta\in\Gamma_M\}$ for the $\Gamma_M$-orbit of $u$, viewed as a point of $X_M$~\cite[\S1.3, p.~72]{Hatcher}.
The maps
$$
  F([u])=\pi_A(u),\qquad G([u])=\pi_A(Mu)
$$
are therefore well defined on $X_M$.
For $u\in\widetilde D$ and $w=\pi_A(u)$, we have $F([u])=w$ and $G([u])=B(w)$.

\begin{lemma}\label{lem:finite-branch-cover}
Let $B$ be a nonconstant limit function on the disk $D$ as in Lemma~\ref{lem:branch-lift}.
Then $w$ and $B(w)$ are algebraically dependent over $\C$ on $D$.
\end{lemma}

\begin{proof}
If $M\in\Gamma$, then $B(w)=w$ by the identity theorem.
We therefore assume that $M\notin\Gamma$.

Fix $u_0\in\widetilde D$ and let $\tau_0$ be the local inverse of $\pi_A$ at $w_0=\pi_A(u_0)$ with $\tau_0(w_0)=u_0$.
A loop based at $w_0$ lifts to a path from $u_0$ to $\gamma u_0$ for some $\gamma\in\Gamma$.
Conversely, any path in $\HH$ joining these two points projects to such a loop.
Thus the germs obtained by continuing $B$ back to $w_0$ are
$$
  B_\gamma=\pi_A\circ M\circ\gamma\circ\tau_0,\qquad \gamma\in\Gamma.
$$
Two such germs agree precisely when $M\circ\gamma_1\circ\tau_0$ and $M\circ\gamma_2\circ\tau_0$ differ by a deck transformation.
Hence
$$
  B_{\gamma_1}=B_{\gamma_2} \iff \Gamma M\gamma_1=\Gamma M\gamma_2 \iff \gamma_1\gamma_2^{-1}\in\Gamma_M.
$$
Since $\Gamma$ acts freely on $\HH$~\cite[\S1.3, pp.~70, 73]{Hatcher}, the last condition is equivalent to $[\gamma_1u_0]=[\gamma_2u_0]$.
Thus the germs correspond bijectively to the points of $F^{-1}(w_0)$.
Path lifting gives the same correspondence over every point of $\widehat{\C}\setminus A$, so $X_M$ is the surface of analytic continuation of $B$.

To prove that $\deg F$ is finite, it suffices to show that only finitely many left $\Gamma$-orbits $\Gamma M\gamma$ occur in $\Gamma M\Gamma$.
No element $\eta M\gamma$ of this double coset fixes a point $u\in\HH$, since otherwise $\pi_A(M\gamma u)=\pi_A(u)=\pi_A(\gamma u)$, contrary to \eqref{eq:noell}.

In the language of hyperbolic geometry, the four punctures $a\in A$ correspond bijectively to the \emph{cusps} of $\HH/\Gamma\simeq\widehat{\C}\setminus A$~\cite[Section~2.1]{FortierBourque}.
For the definition and basic properties of cusps, see McMullen~\cite[Section~2.9, p.~24]{McMullen}.

Recall that a nonidentity element of $\Gamma$ is \emph{parabolic} if and only if it has exactly one fixed point on $\partial\HH=\R\cup\{\infty\}$~\cite[p.~113]{Freitag}.
Each cusp corresponds to a single $\Gamma$-orbit of such fixed points~\cite[Proposition~60, p.~36]{Burrin}.

For each $a\in A$, Wolpert's normalization~\cite[Section~1, pp.~423--424]{Wolpert} gives a local coordinate $q=q_a$ centered at $a$ as in \eqref{eq:hyperbolic-cusp}
  and an automorphism $\sigma_a\in\PSL(\R)$ of $\HH$ such that
\begin{equation}\label{eq:cusp-coordinate}
  q\bigl(\pi_A(\sigma_a(u))\bigr)=e^{2\pi i u} \qquad (\Im u>Y_a)
\end{equation}
for some $Y_a>0$.
Here $\sigma_a$ maps the normalized upper half-plane coordinate $u$ to the original covering coordinate $\sigma_a(u)$.
The parabolic fixed point $\xi_a=\sigma_a(\infty)\in\partial\HH$ represents the cusp corresponding to $a$.
We call the points of
$$
  \Gamma\xi_a=\{\gamma(\xi_a):\gamma\in\Gamma\}\subset\partial\HH
$$
the \emph{cusp lifts} of $a$.

Put $T_1(u)=u+1$ and $P_a=\sigma_a T_1\sigma_a^{-1}$.
By \eqref{eq:cusp-coordinate} and the injectivity of $q_a$ near $a$, we have $\pi_A(\sigma_a(u+1))=\pi_A(\sigma_a(u))$ for large $\Im u$.
The identity theorem gives $P_a\in\Gamma$.
Conversely, if $\gamma\in\Gamma$ fixes $\xi_a$, then $\widetilde\gamma=\sigma_a^{-1}\gamma\sigma_a$ fixes $\infty$ and has the form $su+\beta$ with $s>0$ and $\beta\in\R$.
For large $\Im u$, the identity \eqref{eq:cusp-coordinate} gives
$$
  e^{2\pi i\widetilde\gamma(u)}=e^{2\pi iu}.
$$
Thus $\widetilde\gamma(u)-u$ is a constant integer.
The stabilizer of $\xi_a$ in $\Gamma$ is therefore generated by $P_a$, and the smallest positive real period of $\pi_A\circ\sigma_a$ is $1$.

For $H\in\PSL(\R)$, let $(H_{ij})$ be a matrix of determinant one representing $H$.
Suppose that for every $j\in\Z$ the fixed point equation $T_1^j(H(u))=u$ has no solution in $\HH$.
If $H_{21}\ne0$, clearing denominators gives $H_{21}u^2+(H_{22}-H_{11}-jH_{21})u-(H_{12}+jH_{22})=0$.
Its discriminant $(H_{11}+H_{22}+jH_{21})^2-4$ must be nonnegative, so
$$
  |H_{11}+H_{22}+jH_{21}|\geq2\qquad(j\in\Z).
$$
Taking $j$ nearest to $-(H_{11}+H_{22})/H_{21}$ gives $2\leq |H_{11}+H_{22}+jH_{21}|\leq |H_{21}|/2$.
Thus
\begin{equation}\label{eq:cusp-entry}
  H_{21}=0\quad\text{or}\quad |H_{21}|\ge4.
\end{equation}

We show that each $h\in\Gamma M\Gamma$ maps cusp lifts to cusp lifts.
Since $h\gamma\in\Gamma M\Gamma$ for every $\gamma\in\Gamma$, it suffices to consider $h(\xi_a)$ for $a\in A$.
Suppose that $h(\xi_a)\notin\Gamma\xi_a$.
For $\gamma\in\Gamma$, put $H=\sigma_a^{-1}\gamma h\sigma_a$.
Then $H(\infty)\ne\infty$, so $H_{21}\ne0$.
For each $j\in\Z$ the map
$$
  T_1^jH=\sigma_a^{-1}(P_a^j\gamma h)\sigma_a
$$
has no fixed point in $\HH$.
By \eqref{eq:cusp-entry}, we have $|H_{21}|\ge4$.
Hence, for $z(v)=h\sigma_a(iv)$, $v>0$,
$$
  \Im(\sigma_a^{-1}\gamma z(v)) =\frac{v}{H_{21}^2v^2+H_{22}^2}\le\frac1{16v} \qquad(\gamma\in\Gamma).
$$

The curve $w(v)=\pi_A(z(v))$ leaves every compact subset of $\widehat{\C}\setminus A$ as $v\to\infty$.
Indeed, if $w(v_n)\to w_*\notin A$ for some $v_n\to\infty$, a local inverse $\tau$ of $\pi_A$ at $w_*$ gives $\tau(w(v_n))=\gamma_n z(v_n)$ for suitable $\gamma_n\in\Gamma$.
The preceding estimate would give $\Im(\sigma_a^{-1}\tau(w_*))=0$.
Since $A$ is finite and $w$ is continuous, we have $w(v)\to b$ for some $b\in A$.

For large $v$, choose a continuous logarithm and put $u(v)=(2\pi i)^{-1}\log q_b(w(v))$.
Then $\Im u(v)\to\infty$ and $\pi_A(\sigma_b(u(v)))=w(v)$ by \eqref{eq:cusp-coordinate}.
By uniqueness of path lifting~\cite[Theorem~4.8, p.~22]{Forster}, we have $z(v)=\eta\sigma_b(u(v))$ for a fixed $\eta\in\Gamma$.
Taking limits gives $h(\xi_a)=\eta(\xi_b)$.

We next show that only finitely many slopes occur in the normalized coordinates at the punctures.
Given $a\in A$ and $h\in\Gamma M\Gamma$, we may replace $h$ by $\eta^{-1}h$ for a suitable $\eta\in\Gamma$ so that $h(\xi_a)=\xi_b$ for some $b\in A$.
Then $\sigma_b^{-1}h\sigma_a$ fixes $\infty$, so
\begin{equation}\label{eq:cusp-slope}
  \sigma_b^{-1}h\sigma_a(u)=su+\beta,\qquad s>0,\quad \beta\in\R.
\end{equation}
Replacing $h$ by $P_b^khP_a^\ell$ changes $su+\beta$ to $s(u+\ell)+\beta+k$.
Thus, as $k,\ell$ range over $\Z$, the slope remains fixed and the intercept $\beta'=\beta+k+s\ell$ ranges over $\beta+\Z+s\Z$.

For any $\gamma\in\Gamma$, represent $\sigma_a^{-1}\gamma\sigma_b$ by a real matrix $J=(J_{ij})_{1\leq i,j\leq 2}$ of determinant one.
Then
$$
  J(su+\beta')=\sigma_a^{-1}(\gamma P_b^khP_a^\ell)\sigma_a(u).
$$
Since $\gamma P_b^khP_a^\ell\in\Gamma M\Gamma$, this map has no fixed point in $\HH$.
Its matrix $J\bigl(\begin{smallmatrix}s&\beta'\\0&1\end{smallmatrix}\bigr)$ has determinant $s$.
Thus the discriminant satisfies $(J_{11}s+J_{22}+J_{21}\beta')^2-4s\ge0$, so
\begin{equation}\label{eq:cusp-no-root}
  |J_{11}s+J_{22}+J_{21}\beta'|\ge2\sqrt{s}.
\end{equation}

Choose $\gamma\in\Gamma$ with $\gamma(\xi_b)\ne\xi_a$, so $J(\infty)=\sigma_a^{-1}\gamma(\xi_b)\ne\infty$ and $J_{21}\ne0$.
Take $\gamma=\mathrm{id}$ if $a\ne b$.
If $a=b$, take $\gamma=P_c$ for $c\in A\setminus\{a\}$, since $P_c$ fixes only $\xi_c$.

For any nonzero $t\in\Z+s\Z$, take $\beta'=\beta+jt$ in \eqref{eq:cusp-no-root}, where $j\in\Z$ minimizes the left-hand side.
The expression inside the absolute value changes by $J_{21}t$ when $j$ increases by one.
Hence
$$
  2\sqrt{s}\le |J_{11}s+J_{22}+J_{21}(\beta+jt)| \le \tfrac12|J_{21}t|.
$$
Thus the additive group $\Z+s\Z$ is discrete.
Since it contains $1$, its least positive element is $1/n$ for some positive integer $n$.
Hence $\Z+s\Z=n^{-1}\Z$ and $s=m/n$ with $m,n$ coprime positive integers.
Taking $t=1/n$ gives
\begin{equation}\label{eq:pq}
  4\sqrt{mn}\le |J_{21}|.
\end{equation}
For each $(a,b)\in A^2$ we can fix such a $J$ independently of $h$.
Since $A$ is finite, the bound in \eqref{eq:pq} gives a uniform bound for $mn$.
Thus only finitely many slopes $s=m/n$ occur.

For each $h\in\Gamma M\Gamma$ and $a\in A$, choose $\gamma_a\in\Gamma$ so that $\gamma_a h(\xi_a)=\xi_b$ for some $b\in A$.
Multiplying $\gamma_a$ on the left by a power of $P_b$, we may assume that
$$
  \sigma_b^{-1}\gamma_a h\sigma_a(u)=su+\beta,\qquad 0\le\beta<1.
$$
Allowing $\beta$ to vary over $[0,1]$ gives a compact set of maps $\gamma_a h$ for each $a,b,s$.
Since there are only finitely many choices of $a,b,s$, the union $K$ of these sets is compact.
In particular, every left $\Gamma$-orbit meets $K$.

For $h\in K\cap\Gamma M\Gamma$ we have $\gamma_a=(\gamma_a h)h^{-1}\in\Gamma\cap KK^{-1}$.
The latter set is finite since $\Gamma$ is discrete and $KK^{-1}$ is compact.
Thus for each $a\in A$ there are only finitely many possibilities for $h(\xi_a)=\gamma_a^{-1}(\xi_b)$.
The images of any three distinct $\xi_a$ determine $h$~\cite[Chapter~3, \S3.2, pp.~78--79]{Ahlfors}.
Hence $K\cap\Gamma M\Gamma$ is finite, and so is $\deg F$.

Filling the punctures of this finite covering gives a compact Riemann surface $\overline X_M$ to which $F$ extends as a branched covering of $\widehat{\C}$~\cite[Theorem~8.4, p.~51]{Forster}.
Let $p$ be an added point with $F(p)=a$.
For a sufficiently small disk $V$ about $a$, the component $W$ of $F^{-1}(V)$ containing $p$ satisfies $\overline W\cap F^{-1}(a)=\{p\}$.
Choose $\gamma\in\Gamma$ so that $[\gamma\sigma_a(u)]\in W$ for one $u$ in a half-plane $\Im u>Y$ mapped by $\pi_A\circ\sigma_a$ into $V\setminus\{a\}$.
By connectedness this holds throughout the half-plane.
Thus $[\gamma\sigma_a(u)]\to p$ as $\Im u\to\infty$.
Since $M\gamma$ maps cusp lifts to cusp lifts, there are $b\in A$ and $\eta\in\Gamma$ such that
$$
  \sigma_b^{-1}\eta^{-1}M\gamma\sigma_a(u)=su+\beta,\qquad s=m/n,\quad (m,n)=1.
$$
For large $\Im u$, put $x(u)=[\gamma\sigma_a(u)]$ and $w=F(x(u))$.
Then $q_a(w)=e^{2\pi iu}$ and $q_b(G(x(u)))=e^{2\pi i(su+\beta)}$.
A positive circuit of $w$ about $a$ takes $x(u)$ to $x(u+1)$ and multiplies $q_b(G(x(u)))$ by $e^{2\pi im/n}$.
Since $m$ and $n$ are coprime, the germ of $B$ corresponding to $x(u)$ first returns to itself after $n$ circuits.

Put $d=e_F(p)$ and choose a local coordinate $\xi$ at $p$ with $q_a\circ F=\xi^d$.
Each circuit multiplies $\xi(x(u))$ by $e^{2\pi i/d}$, so $x(u)$ first returns to its starting point after $d$ circuits.
Since distinct points of $F^{-1}(w)$ correspond to distinct germs of $B$ at $w$, we have $d=n$.
Thus $\xi(x(u))^n=e^{2\pi iu}$.
The quotient $\xi(x(u))/e^{2\pi iu/n}$ is a continuous function of $u$ with values in the finite set of $n$th roots of unity.
Hence it is constant on the half-plane, say $\omega$.
We replace $\xi$ by $\xi/\omega$ so that $\xi(x(u))=e^{2\pi iu/n}$.
In this local coordinate we obtain
\begin{equation}\label{eq:local-powers}
  q_a\circ F=\xi^n,\qquad q_b\circ G=e^{2\pi i\beta}\xi^m.
\end{equation}
Thus $G$ extends across $p$ with $G(p)=b$ and $e_G(p)=m$.
In particular,
$$
  D_M:=\overline X_M\setminus X_M=F^{-1}(A)=G^{-1}(A).
$$

For $U=F,G$, all ramification lies in $D_M$ and has total order $4\deg U-|D_M|$.
Riemann--Hurwitz gives
\begin{equation}\label{eq:cover-genus}
  2g(\overline X_M)-2=2\deg F-|D_M|=2\deg G-|D_M|.
\end{equation}
Write $e$ for the common degree.
In particular, the hyperbolic area of $X_M$ is $4\pi e$ by Section~\ref{subsec:areas}.
Choose a M\"obius transformation $T$ whose pole lies outside $A$.
By \eqref{eq:noell}, $T\circ F$ and $T\circ G$ have no common poles.
Since both have degree $e$, the function $T\circ F-T\circ G$ has $2e$ poles and hence $2e$ zeros, counted with multiplicity.
All these zeros occur at points $p$ where $F(p)=G(p)\in A$.

Finally, since $F$ and $G$ are meromorphic on the compact Riemann surface $\overline X_M$, there is a nonzero polynomial $P\in\C[X,Y]$ such that $P(F,G)\equiv0$~\cite[Theorem~8.3, p.~50]{Forster}.
For $u\in\widetilde D$ we have $F([u])=\pi_A(u)$ and $G([u])=B(\pi_A(u))$.
Hence $P(w,B(w))\equiv0$ on $D$ by the identity theorem.
\end{proof}

\subsection{Local degrees at the punctures}\label{subsec:local}

In this subsection, $B$ denotes any nonconstant limit function in Lemma~\ref{lem:branch-lift} arising from either $(f,g)$ or $(g,f)$.
Let $D$ denote the Jordan disk on which $B$ is defined.

A point $p\in D_M$ is \emph{matched} at $a\in A$ if $F(p)=G(p)=a$ and \emph{unmatched} if $F(p)\ne G(p)$.
Its \emph{type} in the matched case is $(e_F(p),e_G(p))$.
If $a\in D\cap A$ and $B(a)=a$, then the local graph $w\mapsto(w,B(w))$ determines a matched point of type $(1,e_B(a))$.

To compare the local degrees for different limits, we use the symmetries of $A$ to choose the same cusp coordinates for all of them.

\begin{lemma}\label{lem:cusp-multipliers}
Suppose that a nonconstant limit function $B_0$ satisfies
$$
  B_0(a_0)=a_0 \qquad\text{and}\qquad e_{B_0}(a_0)=k>1
$$
for some $a_0\in A$.
Then a common M\"obius transformation of $f$ and $g$ puts $A$ in the form $\{0,1,\alpha,\infty\}$, where
$$
  (\alpha,k)\in\{(-1/8,2),\,(-1,3),\,(\lambda,4)\}.
$$

In these coordinates, every nonconstant limit function $B$ on $D$ satisfies
$$
  e_B(a)\in\{1,k\}\qquad (a\in A\cap D,\ B(a)=a).
$$
If $B\ne\mathrm{id}$, the pair $(w,B(w))$ satisfies one of the nondiagonal equations listed for $A$ in Corollary~\ref{cor:models}.
\end{lemma}

\begin{proof}
The identity map has local degree one.
Fix a nonconstant limit $B\ne\mathrm{id}$, where $B=B_0$ is allowed.
Its lift $M$ satisfies \eqref{eq:noell}.
As in the proof of Lemma~\ref{lem:finite-branch-cover}, the two projections $F$ and $G$ have common degree $e$ and $2e$ coincidences counted with multiplicity, all at matched points.
At a matched point of type $(n,m)$, the local expressions in~\eqref{eq:local-powers} give the slope $s=m/n$ in lowest terms.
In particular, $s=e_B(a)$ on the graph of $B$ at a fixed point $a\in A$.

To sharpen~\eqref{eq:pq} to $4\sqrt{mn}\le 9$, we temporarily drop the normalization $\infty\in A$.
A common M\"obius transformation $S$ of $(f,g)$ replaces $B$ by $S\circ B\circ S^{-1}$ and preserves all local degrees.

By a M\"obius transformation sending two points of $A$ to $0$ and $\infty$ and rescaling, we may assume that $A=\{0,\infty,t,1/t\}$ for some $t\in\C\setminus\{0,\pm 1\}$.
Let $\rho_*\in\C\setminus\{0\}$ satisfy $\rho_*^2=(t-1)/(t+1)$.
The M\"obius map $z\mapsto(z-1)/(\rho_*(z+1))$ then sends $A$ to $\{\pm\rho_*,\pm 1/\rho_*\}$, so $0,\infty\notin A$.
For $Q(z)=z^2+z^{-2}$, we have $Q^{-1}(w_*)=A$, where $w_*=Q(\rho_*)$.
Since $Q$ has degree $4$, $Q(z)\mp 2=(z\mp z^{-1})^2$, and the poles of $Q$ at $0$ and $\infty$ are double, the only critical values of $Q$ are $2,-2,\infty$, with local degree two at every preimage.

Thus $\Pi=Q\circ\pi_A$ is an unbranched covering over $\widehat{\C}\setminus\{w_*,2,-2,\infty\}$.
Let $\tau_1,\tau_2$ be two local inverses of $\Pi$ at the same point $w\in\widehat{\C}\setminus\{w_*,2,-2,\infty\}$.
Since $Q(\pi_A(\tau_1(w)))=Q(\pi_A(\tau_2(w)))=w$, there is a symmetry $\varphi(z)=\pm z$ or $\pm 1/z$ preserving $A$ such that $\varphi(\pi_A(\tau_1(w)))=\pi_A(\tau_2(w))$.
We lift $\varphi$ to an automorphism $L$ of $\HH$ with $L(\tau_1(w))=\tau_2(w)$.
Then
\begin{equation}\label{eq:inverse-lift}
  \pi_A\circ L=\varphi\circ\pi_A,\qquad \Pi\circ L=\Pi,\qquad \tau_2=L\circ\tau_1.
\end{equation}
The last equality follows from the uniqueness of local inverses, and the first gives $L\Gamma L^{-1}=\Gamma$, since $L\gamma L^{-1}$ is a deck transformation of $\pi_A$ for every $\gamma\in\Gamma$.

We take $\sigma_{\rho_*}=\mathrm{id}$ in~\eqref{eq:cusp-coordinate}.
If $\psi$ is the local inverse of $Q$ with $\psi(w_*)=\rho_*$, then $\tau=(2\pi i)^{-1}\log(q_{\rho_*}\circ\psi)$ is a local inverse of $\Pi$ at $w\ne w_*$ near $w_*$.
Since $q_{\rho_*}\circ\psi$ has a simple zero at $w_*$, a positive circuit about $w_*$ continues $\tau$ to $T_1\circ\tau$.

We choose three standard positive loops based at $w$, one around each of the critical values $2,-2,\infty$, whose product is homotopic to a negative circuit about $w_*$.
By~\eqref{eq:inverse-lift}, analytic continuation along the $j$-th loop gives $L_j\circ\tau$.
Each critical point of $Q$ has local degree two, so $L_j^2=\mathrm{id}\ne L_j$.
The product of the loops gives $L_1L_2L_3=T_1^{-1}$.
These $L_j$ generate all lifts of the four symmetries $\varphi(z)=\pm z,\pm 1/z$.
Indeed, a path from $\tau(w)$ to $L(\tau(w))$ avoiding the critical points of $\Pi$ projects to a loop along which $\tau$ continues to $L\circ\tau$,
  and the three loops generate $\pi_1(\widehat{\C}\setminus\{w_*,2,-2,\infty\},w)$.

Since $L_j=L_j^{-1}\ne\mathrm{id}$, any determinant-one matrix representing $L_j$ has trace zero.
With an appropriate choice of sign, we may write
$$
  L_j=\begin{pmatrix}t_jx_j&-t_j^2x_j-1/x_j\\ x_j&-t_jx_j\end{pmatrix}, \qquad t_j\in\R,\quad x_j>0,\quad j=1,2,3.
$$
The fixed point of $L_j$ in $\HH$ is $t_j+i/x_j$.
Since horizontal translations commute with $T_1$, we may assume $t_1=0$.
With $\bigl(\begin{smallmatrix}1&-1\\0&1\end{smallmatrix}\bigr)$ for $T_1^{-1}$, both matrices in $L_1L_2=T_1^{-1}L_3$ have negative trace since $x_1,x_2,x_3>0$, so the matrices agree.
Comparing entries gives
\begin{equation}\label{eq:three-centres}
  t_2=\frac{x_3}{x_1x_2},\qquad t_3=t_2+\frac{x_1}{x_2x_3}=1-\frac{x_2}{x_1x_3},\qquad x_1^2+x_2^2+x_3^2=x_1x_2x_3.
\end{equation}

Among triples of lifts satisfying $L_j^2=\mathrm{id}\ne L_j$ and $L_1L_2L_3=T_1^{-1}$ that generate all lifts, we choose one minimizing $x_1+x_2+x_3$.
Viewing the last equation in~\eqref{eq:three-centres} as a quadratic in $x_1$, nonnegativity of its discriminant gives $x_2^2x_3^2\ge 4(x_2^2+x_3^2)$ and hence $x_2,x_3>2$, and similarly $x_1>2$.
Since $\Pi\circ L_j=\Pi$, each fixed point $t_j+i/x_j$ is a critical point of $\Pi$.
For $x_j\le C$, periodicity allows us to translate these points into the compact rectangle $0\le\Re u\le 1$, $1/C\le\Im u\le 1/2$.
This rectangle contains only finitely many critical points of $\Pi$, so only finitely many $x_j\le C$ occur and the minimum is attained.

We may assume without loss of generality that $x_1\le x_2\le x_3$.
Indeed, the triple $(L_2,L_3,T_1L_1T_1^{-1})$ cyclically permutes the parameters $x_1,x_2,x_3$ and preserves the product $T_1^{-1}$.
Since $L_3L_2L_1=T_1$, we may reverse the triple and conjugate it by $u\mapsto-\bar u$
  to restore the product $T_1^{-1}$ on the conjugate surface without changing the imaginary parts of the fixed points.
In this case we conjugate the covering and the correspondence as well, which changes $\beta$ to $-\beta$ in~\eqref{eq:local-powers} and preserves the local degrees.
We translate again to set $t_1=0$.

Let $L_4=L_2L_3L_2=L_1T_1^{-1}L_2$.
The triple $(L_1,L_4,L_2)$ preserves the product $T_1^{-1}$ and generates the same group, since $L_3=L_2L_4L_2$.
From the matrix of $L_1T_1^{-1}L_2$ and the identities in~\eqref{eq:three-centres}, we obtain
$$
  x_4=|(L_4)_{21}|=x_1x_2(1-t_2)=x_1x_2-x_3=(x_1^2+x_2^2)/x_3.
$$
Minimality now gives $x_3\le x_4$.
Since $x_2\le x_3$ and $(x_3-x_2)(x_4-x_2)=x_1^2-(x_1-2)x_2^2\ge 0$, we have $(x_1-2)x_2^2\le x_1^2$.
Using $x_1\le x_2$ then yields $x_1\le 3$, while $x_2\le x_3$ and $2x_3\le x_3+x_4=x_1x_2$ yield $1/x_1\le t_2\le 1/2$.
Together,
\begin{equation}\label{eq:triangle-bounds}
  (x_1-2)x_2^2\le x_1^2,\qquad 2<x_1\le 3,\qquad \frac13\le\frac1{x_1}\le t_2\le\frac12 .
\end{equation}

We fix this triple $(L_1,L_2,L_3)$ independently of $B$ and use the same local coordinates for all $B$ and the models below.
We keep $\sigma_{\rho_*}=\mathrm{id}$ and define $q_{\rho_*}$ by~\eqref{eq:cusp-coordinate}.
For each $a\in A\setminus\{\rho_*\}$, let $\varphi\in\{\pm z,\pm 1/z\}$ be the unique symmetry with $\varphi(\rho_*)=a$.
We choose a lift $\sigma_a$ of $\varphi$ and put $q_a=q_{\rho_*}\circ\varphi^{-1}$.
The first identity in~\eqref{eq:inverse-lift} then gives~\eqref{eq:cusp-coordinate} at $a$.

Let $p$ be matched at $a$ with type $(n,m)$.
In the coordinates just chosen, the lift in the proof of~\eqref{eq:local-powers} is
$$
  M_a=\sigma_a^{-1}\eta^{-1}M\gamma\sigma_a,\qquad M_a(u)=su+\beta,\qquad s=m/n.
$$
Since $\pi_A\circ\sigma_a=\varphi\circ\pi_A$, conjugation by $\sigma_a$ amounts to applying $\varphi^{-1}$ to both projections.
In particular, $M_a$ satisfies~\eqref{eq:noell}.
If we interchange $F$ and $G$, then $M_a$ is replaced by its inverse, so we may assume $m\ge n$.

The transformation $J=L_1T_1^{-1}L_1^{-1}$ belongs to $\Gamma$ and satisfies $J(u)=u/(x_1^2u+1)$.
Since $\sigma_a$ normalizes $\Gamma$, we may use $J$ in~\eqref{eq:pq} at $a$.
Thus $4\sqrt{mn}\le x_1^2\le 9$, so $mn\le 5$.
If $n\ge 2$, coprimality would give $m\ge 3$.
Hence $n=1$ and $1\le m\le 5$.

We write $\kappa=m$, so that $M_a(u)=\kappa u+\beta$.
We apply \eqref{eq:cusp-entry} to pairs of lifts of the same symmetry.
For $i=1,2,3,4$ we have $t_i=L_i(\infty)$, where
$$
  t_3=1-\frac{1}{x_1^2t_2},\qquad t_4=\frac{1}{x_1^2(1-t_2)}
$$
by~\eqref{eq:three-centres} and $L_4=L_1T_1^{-1}L_2$.
Since the symmetries commute and $L_4=L_2L_3L_2$, the maps $L_3,L_4$ lift the same symmetry.

Whenever $L_i$ and $L_j$ lift the same symmetry, we have $L_jL_i^{-1}\in\Gamma$.
For any $\ell\in\Z$, we put $H=L_i^{-1}T_1^\ell M_aL_j$.
For every $\nu\in\Z$ we have
$$
  L_i T_1^\nu H L_i^{-1} =(L_iT_1^\nu L_i^{-1})T_1^\ell M_a(L_jL_i^{-1}) \in\Gamma M_a\Gamma.
$$
Thus $T_1^\nu H$ has no fixed point in $\HH$.
From the lower left entry of $H$ and~\eqref{eq:cusp-entry} we obtain
\begin{equation}\label{eq:lift-entry}
  x_ix_j|\kappa t_j+\beta+\ell-t_i| =\sqrt{\kappa}\,|H_{21}|\in\{0\}\cup[4\sqrt{\kappa},\infty).
\end{equation}

Suppose first that $\kappa>1$.
Reducing $\beta$ modulo one, we may assume $|\beta|\le 1/2$.
With $i=j=1$ and $\ell=0$, the left-hand side of~\eqref{eq:lift-entry} is $x_1^2|\beta|\le 9/2<4\sqrt{\kappa}$.
Hence $\beta=0$, so $M_a(u)=\kappa u$ and $q_a\circ G=(q_a\circ F)^\kappa$.
For $\beta'=-1$, \eqref{eq:cusp-no-root} applied to $J$ gives $|\kappa+1-x_1^2|\ge 2\sqrt{\kappa}$.
Since $x_1^2\ge 4\sqrt{\kappa}>\kappa+1$, we obtain
$$
  (1+\sqrt{\kappa})^2\le x_1^2\le 9.
$$
Thus $\kappa\in\{2,3,4\}$.
If $\kappa=4$, then $x_1=3$, so $x_2=x_3=3$ by~\eqref{eq:triangle-bounds} and~\eqref{eq:three-centres}.

For $\kappa=2,3$, we put $D(\theta)=(\kappa-1)\theta x_2^2-x_1^2$.
Since $x_3x_4=x_1^2+x_2^2$, we have
$$
  x_3x_4(\kappa t_4-t_3)=D(t_2),\qquad x_3x_4(\kappa t_3+1-\kappa-t_4)=-D(1-t_2).
$$
With $(i,j,\ell)=(3,4,0)$ and $(4,3,1-\kappa)$ in~\eqref{eq:lift-entry}, each of $|D(t_2)|$ and $|D(1-t_2)|$ is either zero or at least $4\sqrt{\kappa}$.
With $i=j=2$ and $\ell=0$, we obtain $(\kappa-1)t_2x_2^2\ge 4\sqrt{\kappa}$, since $t_2>0$.
On the other hand, since $(1-1/x_1)/(x_1-2)$ is decreasing for $x_1>2$, it follows from~\eqref{eq:triangle-bounds} and $x_1\ge 1+\sqrt{\kappa}$ that
$$
  \frac{(\kappa-1)(1-t_2)x_2^2}{x_1^2} \le\frac{(\kappa-1)(1-1/x_1)}{x_1-2} \le\sqrt{\kappa}.
$$
Since $t_2\le 1/2$ and $x_1\le 3$, it follows that
$$
  -4\sqrt{\kappa}<4\sqrt{\kappa}-9 \le D(t_2)\le D(1-t_2) \le 9(\sqrt{\kappa}-1)<4\sqrt{\kappa}.
$$
Thus both values vanish, giving $t_2=1/2$ and $2x_1^2=(\kappa-1)x_2^2$.

Substitution in~\eqref{eq:three-centres} gives $x_1^2=2(\kappa+1)$ for $\kappa=2,3$.
Including the case $\kappa=4$, we obtain
$$
  \begin{array}{c@{\quad}|@{\quad}c@{\quad}c@{\quad}c}
    \kappa&2&3&4\\ \hline
    (x_1^2,x_2^2,x_3^2)&(6,12,18)&(8,8,16)&(9,9,9).
  \end{array}
$$

The graph of $B_0$ at $a_0$ gives a point of type $(1,k)$.
Since the same triple applies to all limits in either order, the column $\kappa=k$ is the only one possible.

Suppose now that $\kappa=1$.
Reducing $\beta$ modulo one, we have $0<\beta<1$, since an integral translation would contradict \eqref{eq:noell}.
With $i=j=1$ and $\ell=0,-1$, \eqref{eq:lift-entry} gives
$$
  \frac{4}{x_1^2}\le\beta\le 1-\frac{4}{x_1^2}.
$$
This excludes $k=2$.
For $k=3,4$ we have $x_1=x_2$, so that $x_3x_4=2x_1^2$ and $t_3-t_4=1/2$.
With $(i,j,\ell)=(3,4,0)$, the left-hand side of~\eqref{eq:lift-entry} is
$$
  2x_1^2\left|\beta-\frac12\right|\le x_1^2-8\le 1<4.
$$
Consequently $\beta=1/2$ and $q_a\circ G=-q_a\circ F$.

In both cases the difference $q_a\circ F-q_a\circ G$ has a simple zero at $p$.
Thus there are $2e$ distinct matched points.
If $U$ is the set of unmatched punctures, then $|D_M|=2e+|U|$.
By~\eqref{eq:cover-genus},
$$
  |U|=2-2g(\overline X_M),\qquad g(\overline X_M)\le 1.
$$

The triple determines the punctured sphere up to complex conjugation.
Indeed, the identities in~\eqref{eq:three-centres} determine $t_2,t_3$ and hence $L_1,L_2,L_3$.
We write $\pi_A\circ L_j=\varphi_j\circ\pi_A$.
Each $L_j$ fixes a point in $\HH$, so none is a deck transformation.
Since $\varphi_1\varphi_2\varphi_3=\mathrm{id}$, the three maps are the three nonidentity elements of the Klein four-group of symmetries used above.
A word in the $L_j$ belongs to $\Gamma$ precisely when the numbers of occurrences of the three generators have the same parity.
Since the $L_j$ generate all lifts of these symmetries, this determines $\Gamma$ and hence $\HH/\Gamma$.

To identify $A$, we compare the three columns with the models in cases~\ref{it:gundersen}, \ref{it:reinders} and~\ref{it:steinmetz} of Corollary~\ref{cor:models}.
The corresponding four-point sets are, respectively,
$$
  A_2=\{0,1,-1/8,\infty\},\qquad A_3=\{0,1,-1,\infty\},\qquad A_4=\{0,1,\lambda,\infty\}.
$$
On each compact parameter surface we denote the two functions by $x,y$.
In the definitions of matched points, unmatched points and types, we replace $F,G,A$ by $x,y,A_j$.

Gundersen's example~\cite[pp.~458--459]{Gundersen} has the following parametrization on the $t$-sphere~\cite[pp.~79--80]{SteinCurves}:
\begin{equation}\label{eq:gparam}
  x=\frac{t+1}{(t-1)^2},\qquad y=\frac{(t+1)^2}{8(t-1)}.
\end{equation}
These functions satisfy~\eqref{eq:model-gundersen}.
The parameters $-1,3,-3,1$ give $0,1,-1/8,\infty$, respectively, of types $(1,2),(1,2),(2,1),(2,1)$.
The remaining punctures $0,\infty$ give the unmatched pairs $(1,-1/8),(0,\infty)$, both simple in each projection.
By interchanging $x$ and $y$, we obtain~\eqref{eq:model-gundersen-transpose}.

Reinders' elliptic example~\cite[p.~1735]{ChenChenOuTsai} can be written on the compact surface of $v^2=u(u+1)(u+4)$ as
\begin{equation}\label{eq:rparam}
  x=\frac{uv}{4(u+1)},\qquad y=\frac{(u+4)v}{4(u+1)^2}.
\end{equation}
Substitution gives~\eqref{eq:model-reinders}, the equation in~\cite[p.~83]{SteinCurves}.
The zeros and poles lie over $0,-4$ and $-1,\infty$, respectively.
Since
$$
  x^2-1=\frac{(u-2)(u+2)^3}{16(u+1)},\qquad y^2-1=\frac{(u+2)(u-2)^3}{16(u+1)^3}
$$
and $x=y$ over $u=\pm 2$, each of $0,1,-1,\infty$ has exactly two matched points, of types $(1,3)$ and $(3,1)$.

For the Steinmetz model~\eqref{eq:model-steinmetz}, we take two functions from the triple in~\cite[pp.~94--96]{SteinTriple} and rewrite the parametrization in~\cite[p.~83]{SteinCurves} as
\begin{equation}\label{eq:sparam}
  r^2t^2+4(r+t)=0,\qquad x=\Phi(r),\quad y=\Phi(t),\qquad \Phi(r)=\frac{1+\lambda}{3}\left(1-\frac{r^2+2/r}{3}\right).
\end{equation}
The discriminant in $t$ is $16(1-r^3)$, so the double cover of the $r$-sphere has four critical values and genus one.
Substitution in~\eqref{eq:model-steinmetz}, using $r+t=-(rt)^2/4$ and $\lambda^2=\lambda-1$, gives $P_S(x,y)=0$.
Since $3-r^2-2/r=-(r-1)^2(r+2)/r$, the points $(1,-2),(-2,1),(-2,-2)$ over zero have types $(4,1),(1,4),(1,1)$, respectively.
If we multiply both parameters by a primitive cube root of unity, the values $0,1,\lambda$ are cycled.
Over infinity the same types occur at $(\infty,0),(0,\infty),(0,0)$.

The three models have $\deg x=\deg y=d_0$ and a point $p$ of type $(1,j)$, with $(d_0,j)=(2,2),(4,3),(6,4)$, respectively.
Let $\psi\colon\Sigma\to\widetilde C$ be the natural map from the parameter surface to the normalization of its image, and write $x=X\circ\psi$, $y=Y\circ\psi$.
Since $e_x(p)=1$, we have $e_\psi(p)=1$ and $e_Y(\psi(p))=j$.
Thus
$$
  \deg\psi=\frac{d_0}{\deg Y}\le\frac{d_0}{j}<2.
$$
It follows that $\deg\psi=1$, so $\Sigma$ is the normalization of the image.
The irreducible equation of the image has bidegree $(d_0,d_0)$ since $\deg X=\deg Y=d_0$.
It divides the stated model equation of the same bidegree, proving irreducibility.

For $j=2,3,4$, the listed points exhaust $x^{-1}(A_j)=y^{-1}(A_j)$ and account for all ramification by Riemann--Hurwitz.
For a M\"obius map $T$ with pole outside the coincidence values of $x,y$, the difference $T\circ x-T\circ y$ has $2d_0$ zeros counted with multiplicity.
The $2d_0$ matched points exhaust these zeros.
Thus $x,y$ restrict to unbranched coverings of $\widehat{\C}\setminus A_j$ with no coincidences.
On the universal cover of $\Sigma\setminus x^{-1}(A_j)$ we may write $x,y$ as $\pi_{A_j},\pi_{A_j}\circ M_j$, where $M_j\in\PSL(\R)$ satisfies
$$
  \pi_{A_j}(M_j u)\ne\pi_{A_j}(u)\qquad(u\in\HH).
$$
Since $\Sigma$ is the normalization, distinct sheets of $x$ give distinct germs of $y$ as a function of $x$.
Hence $\Sigma\setminus x^{-1}(A_j)\simeq X_{M_j}$.

The calculation at a point of type $(1,j)$ gives the column $\kappa=j$ for $\widehat{\C}\setminus A_j$.
Thus $\widehat{\C}\setminus A$ and $\widehat{\C}\setminus A_k$ have the same triple and are conformally equivalent up to conjugation.
The equivalence extends across the punctures.
Complex conjugation fixes $A_2$ and $A_3$ pointwise, and $w\mapsto 1-\bar w$ preserves $A_4$ since $1-\bar\lambda=\lambda$.

Hence $S(A)=A_k$ for some M\"obius transformation $S$.
For the limits and the models we use the same covering and cusp coordinates
$$
  \pi_{A_k}=S\circ\pi_A,\qquad \widetilde q_{S(a)}=q_a\circ S^{-1}\quad(a\in A).
$$
We again write $A,\pi_A,q_a$ for the normalized set, covering and coordinates.
The local relations $q_a\circ G=(q_a\circ F)^k$ and $q_a\circ G=-q_a\circ F$ are preserved under complex conjugation.

Over each $a\in A$, the two unequal types occur on the Gundersen model and its transpose for $k=2$, and on the Reinders model for $k=3$.
In the latter case, $w\mapsto -w$ and $w\mapsto 1/w$ preserve $A$ and fix precisely $0,\infty$ and $1,-1$, respectively, giving type $(1,1)$.
For $k=4$, all three types occur on the Steinmetz model.

The calculation at a matched point therefore applies to all the nondiagonal models and to every $B\ne\mathrm{id}$ in the lemma.
In the product coordinates $u=q_a(x)$, $v=q_a(y)$ at $(a,a)$ it gives
$$
  v=u^k\quad\text{for }(1,k),\qquad u=v^k\quad\text{for }(k,1),\qquad v=-u\quad\text{for }(1,1).
$$
In particular, at a matched point of type $(1,1)$ on a nondiagonal model, the derivative of $y$ with respect to $x$ is $-1$ in a common local coordinate at $a$.

We choose a matched point $p$ of $F$ and $G$, and put $a=F(p)=G(p)$.
The germ of $(F,G)$ at $p$ lies on the model branch at $(a,a)$ of the same ordered type.
By the identity theorem the corresponding model equation holds on $\overline X_M$ and hence on the graph of $B$.
\end{proof}

\subsection{Model curves and multiplicities of shared points}\label{subsec:models}

For $i=0,\ldots,6$, we denote by $C_i$ the closure in $\widehat{\C}\times\widehat{\C}$
  of the affine curve defined by equation \hyperref[cor:models]{$(\ref*{sec:main}.i)$} of Corollary~\ref{cor:models}.
In particular, $\hyperref[eq:model-diagonal]{C_0}=\Delta$ is the \emph{diagonal}.

A shared point $p\in E$ has \emph{type} $(m,n)$ if $(e_f(p),e_g(p))=(m,n)$, that is, if $p\in E_{m,n}$.

\begin{proposition}\label{prop:model-limits}
A common M\"obius transformation of $f$ and $g$ puts $A$ in one of the three forms in Table~\ref{tab:model-curves}.
The following assertions hold for both $(f,g)$ and $(g,f)$ in these coordinates, with the same value of $k$ listed for $A$.
\begin{enumerate}
  \item\label{it:equations}
    Every nonconstant limit function $B$ as in Lemma~\ref{lem:branch-lift} is either the identity or has its graph on one of the curves listed for $A$.
  \item\label{it:types}
    Outside a set $E_0\subseteq E$ with $\bN(r,E_0)=o(T(r,f))$, every shared point with unequal multiplicities has type $(1,k)$ or $(k,1)$.
\end{enumerate}
\par\smallskip
\noindent\begin{minipage}{\linewidth}
    \normalfont\centering
    \captionsetup{type=table}
    \caption{Nondiagonal model curves and the corresponding values of $k$}
    \label{tab:model-curves}
    $\begin{array}{c@{\qquad}c@{\qquad}c}
      A & \text{Nondiagonal curves} & k\\
      \hline
      \{0,1,-1/8,\infty\} & \hyperref[eq:model-gundersen]{C_3},\ \hyperref[eq:model-gundersen-transpose]{C_4} & 2\\
      \{0,1,-1,\infty\} & \hyperref[eq:model-reciprocal]{C_1},\ \hyperref[eq:model-negative]{C_2},\ \hyperref[eq:model-reinders]{C_5} & 3\\
      \{0,1,\lambda,\infty\} & \hyperref[eq:model-steinmetz]{C_6} & 4
    \end{array}$
\end{minipage}\par
\end{proposition}

\begin{proof}
Fix an integer $K\ge2$.
For each $a\in A$, the $a$-points of $f$ of multiplicity greater than $K$ contribute at most $N(r,a;f)/K$ to $D_A(r)$, and similarly for $g$.
Summing over $A$ and using the first main theorem and \eqref{eq:fourcount},
  we obtain the bound $(8/K)T(r,f)+o(T(r,f))$ for the contribution of all shared points with either multiplicity greater than $K$.

By \eqref{eq:onesimple}, the points simple for exactly one function contribute at least $(2/3)T(r,f)+o(T(r,f))$.
For $K>12$ we have $8/K<2/3$, so the finitely many types $(1,j)$ and $(j,1)$ with $2\le j\le K$ cannot all contribute $o(T(r,f))$.
Since $A$ is finite, after interchanging $f$ and $g$ if necessary we can fix $a\in A$ and $j$ such that the contribution of type $(1,j)$ over $a$ is not $o(T(r,f))$.

By Lemma~\ref{lem:island-count}, the univalent islands over $D_a$ containing these points form a family $\mathcal F$ with $I(r,\mathcal F)\ne o(T(r,f))$.
For $U\in\mathcal F$, let $Z_U=(f|_U)^{-1}$.
Since $e_g(Z_U(a))=j$, Proposition~\ref{prop:branch-limit}\,\ref{it:marked} and Lemma~\ref{lem:branch-lift} give a nonconstant limit $B_0$ with $B_0(a)=a$ and $e_{B_0}(a)=j$.
Lemma~\ref{lem:cusp-multipliers} gives the normalization in Table~\ref{tab:model-curves} with $k=j$ and proves \ref{it:equations} for both $(f,g)$ and $(g,f)$.

For \ref{it:types}, put $E_0=E_{\ne}\setminus(E_{1,k}\cup E_{k,1})$.
For $j\ge2$ with $j\ne k$, each of the types $(1,j)$ and $(j,1)$ contributes $o(T(r,f))$.
Otherwise we would obtain a limit function of local degree $j$ at a fixed point in $A$, contrary to Lemma~\ref{lem:cusp-multipliers}.
By \eqref{eq:onesimple}, the points multiple for both functions also contribute $o(T(r,f))$.
Summing over $2\le j\le K$ with $j\ne k$ and using the bound for $j>K$ gives $\bN(r,E_0)\le(8/K)T(r,f)+o(T(r,f))$ for every integer $K>k$.
For each $K$, choose $R_K$ so that the exceptional radii above $R_K$ have total length less than $2^{-K}$.
Outside the union of these tails, $\limsup_{r\to\infty}\bN(r,E_0)/T(r,f)\le8/K$ for every $K>k$.
Letting $K\to\infty$ proves~\ref{it:types}.
\end{proof}

On the normalization $X_i$ of $C_i$, let $x,y$ be the projections, $e_i$ their common degree and $m_i$ the number of matched points with $e_x\ne e_y$.
Table~\ref{tab:model-data} summarizes the computations of Section~\ref{subsec:local} for the sets $A$ in Table~\ref{tab:model-curves}.
\par\medskip
\noindent\begin{minipage}{\linewidth}
    \normalfont\centering
    \captionsetup{type=table}
    \caption{Degrees, genera and matched points of the model curves}
    \label{tab:model-data}
    $\begin{array}{c@{\quad}l@{\quad}c@{\quad}c@{\quad}c@{\quad}c}
      \text{Curve} & \text{Model} & e_i & \text{Genus} & \text{Matched points} & m_i\\ \hline
      \hyperref[eq:model-diagonal]{C_0} & \text{Diagonal} & 1 & 0 & 4 & 0\\
      \hyperref[eq:model-reciprocal]{C_1},\ \hyperref[eq:model-negative]{C_2} & \text{M\"obius} & 1 & 0 & 2 & 0\\
      \hyperref[eq:model-gundersen]{C_3},\ \hyperref[eq:model-gundersen-transpose]{C_4} & \text{Gundersen and its transpose} & 2 & 0 & 4 & 4\\
      \hyperref[eq:model-reinders]{C_5} & \text{Reinders} & 4 & 1 & 8 & 8\\
      \hyperref[eq:model-steinmetz]{C_6} & \text{Steinmetz} & 6 & 1 & 12 & 8
    \end{array}$
\end{minipage}\par\medskip

In sums over $i\ge1$, we use only the indices listed for $A$ in Table~\ref{tab:model-curves}.
On these $X_i$ and on $X_0$, $x$ is unramified over any ordinary disk $D$.
Its inverse branches $\sigma$ extend throughout $D$.
The \emph{model branches} on $D$ are the functions $y\circ\sigma$, including the identity from $\Delta$.

\section{Counting islands on the model surfaces}\label{sec:counts}

Let $a\in A$ and let $p$ be a shared $a$-point of type $(1,j)$ with $j\geq1$.
For the inverse branch $Z$ of $f$ with $Z(a)=p$ we have $e_{g\circ Z}(a)=e_g(p)=j$.
By Lemma~\ref{lem:island-count}, up to an $o(T(r,f))$ error in the integrated count,
  the shared points of type $(1,j)$ can be counted on complete univalent islands of $f$ over fixed disks $D_a$ about $a\in A$.
To compare these counts across different $a\in A$, we restrict these inverse branches $Z$ to ordinary disks.

Throughout this section and the next, we consider only the diagonal $\hyperref[eq:model-diagonal]{C_0}$ and the curves listed for $A$ in Table~\ref{tab:model-curves}.
By Table~\ref{tab:model-data}, $X_i$ has $2e_i-m_i$ matched points of type $(1,1)$ for $i\ge1$, whereas all four matched points on the diagonal have type $(1,1)$.
By Riemann--Hurwitz, $x$ and $y$ have the same total ramification $R_i$.
As we saw in Section~\ref{subsec:local}, $x$ ramifies only at points of type $(k,1)$ and $y$ only at points of type $(1,k)$, each with ramification order $k-1$.
Hence there are $m_i/2$ points of each type and
\begin{equation}\label{eq:ramification}
  2R_i=(k-1)m_i.
\end{equation}

For each ordinary Jordan disk $D$, we consider the space of holomorphic maps from $D$ into $\widehat{\C}$ with the topology of locally uniform convergence in the chordal metric.
Distinct sheets give distinct functions, even when their graphs meet.
We may therefore choose pairwise disjoint neighborhoods $\mathcal U_b$ of the model branches and the constants in $A$.
Let $\mathcal F_b$ consist of the univalent islands $U$ of $f$ over $D$ with $g\circ(f|_U)^{-1}\in\mathcal U_b$.
Fix one such disk $D$, choose one branch $b_i$ of each $C_i$ on $D$ and put
$$
  \mathcal I_i(r)=I(r,\mathcal F_{b_i}).
$$
In particular, $b_0=\mathrm{id}$.

\Needspace{9\baselineskip}
\begin{lemma}\label{lem:island-counts}
For every branch $b$ of $C_i$ on any fixed ordinary disk, $I(r,\mathcal F_b)=\mathcal I_i(r)+o(T(r,f))$.
Moreover,
\begin{equation}\label{eq:branch-counts}
  \begin{aligned}
    2\bN(r,E_{1,k})&\le\sum_{i\geq 1} m_i\mathcal I_i(r)+o(T(r,f)),\\
    \bN(r,E_{1,1})&\le 4\mathcal I_0(r) +\sum_{i\geq 1}(2e_i-m_i)\mathcal I_i(r)+o(T(r,f)).
  \end{aligned}
\end{equation}
\end{lemma}

\begin{proof}
Let $D$ be an ordinary disk and let $\mathcal F$ consist of the univalent islands $U$ of $f$ over $D$ for which $g\circ(f|_U)^{-1}$ lies outside all the chosen neighborhoods $\mathcal U_b$.
Then $I(r,\mathcal F)=o(T(r,f))$.
Otherwise Proposition~\ref{prop:branch-limit}\,\ref{it:ordinary} and Lemma~\ref{lem:branch-lift} give a sequence $U_n\in\mathcal F$ with $g\circ(f|_{U_n})^{-1}\to B$ locally uniformly on $D$.
If $B$ is constant, its value lies in $A$.
Otherwise, by Proposition~\ref{prop:model-limits}\,\ref{it:equations}, the graph of $B$ lies on some $C_i$, possibly $C_0$.
For the $e_i$ inverse branches $\sigma\colon D\to X_i$ of $x$ we have
$$
  \prod_{\sigma}(B-y\circ\sigma)\equiv0\quad\text{on }D.
$$
By the identity theorem, $B\equiv y\circ\sigma$ on $D$ for one fixed $\sigma$.
In either case, $g\circ(f|_{U_n})^{-1}\in\mathcal U_B$ for all large $n$, contradicting $U_n\in\mathcal F$.

For each $b$, choose a smaller neighborhood $\mathcal U_b'\subset\mathcal U_b$.
Denote the corresponding families of islands by $\mathcal F_b'$ and the exceptional family by $\mathcal F'$.
The same argument gives $I(r,\mathcal F')=o(T(r,f))$.
Since the original neighborhoods are pairwise disjoint, $\mathcal F_b\setminus\mathcal F_b'\subset\mathcal F'$ and hence
$$
  0\le I(r,\mathcal F_b)-I(r,\mathcal F_b') \le I(r,\mathcal F')=o(T(r,f)).
$$

Let $D'\Subset D$ be a Jordan disk.
At each counting radius, restriction of the inverse branches maps the complete univalent islands over $D$ injectively into those over $D'$.
By continuity of restriction, we may choose the smaller neighborhoods on $D$ so that $\mathcal U_b'$ maps into $\mathcal U_{b|_{D'}}$ for every $b$.
By the identity theorem, the model branches and constants remain distinct on $D'$.
Since the neighborhoods on $D'$ are disjoint, only islands in $\mathcal F_b'$ or $\mathcal F'$ can map into $\mathcal F_{b|_{D'}}$.
The complete univalent islands over $D'$ missed by the injection have integrated count $I_1(r,D')-I_1(r,D)$.
By~\eqref{eq:island},
$$
  \begin{aligned}
    0&\le I(r,\mathcal F_{b|_{D'}})-I(r,\mathcal F_b')\\
    &\le I(r,\mathcal F')+I_1(r,D')-I_1(r,D)=o(T(r,f)).
  \end{aligned}
$$
It follows that $I(r,\mathcal F_b)=I(r,\mathcal F_{b|_{D'}})+o(T(r,f))$.

Fix $i$.
The sheets $\sigma(D)$ of $x$ over ordinary disks form an open cover of $X_i\setminus x^{-1}(A)$.
If two sheets $\sigma_1(D_1)$ and $\sigma_2(D_2)$ meet at $p$, then by uniqueness of the local inverse, $\sigma_1$ and $\sigma_2$ agree on a small disk $D'\Subset D_1\cap D_2$ about $x(p)$.
Comparing $y\circ\sigma_1$ and $y\circ\sigma_2$ with their common restriction to $D'$, we obtain
$$
  I(r,\mathcal F_{y\circ\sigma_1}) =I(r,\mathcal F_{y\circ\sigma_2})+o(T(r,f)).
$$
Let $S$ be the union of all sheets $\sigma(D)$ for which $I(r,\mathcal F_{y\circ\sigma})=\mathcal I_i(r)+o(T(r,f))$.
Then $S$ is open and contains the sheet defining $b_i$.
Every sheet meeting $S$ satisfies the same estimate and is therefore contained in $S$.
Thus the complement of $S$ is also open.
Since $X_i\setminus x^{-1}(A)$ is connected, $S=X_i\setminus x^{-1}(A)$ and every sheet satisfies the estimate.
This proves the first assertion.

For each $a\in A$, choose the disk $D_a$ in Lemma~\ref{lem:island-count} sufficiently small that all model germs at $(a,a)$ with $e_x=1$ are graphs over $D_a$.
Fix an ordinary disk $V_a\Subset D_a\setminus\{a\}$.
For $j=1$ or $k$, consider the univalent islands $U$ over $D_a$ for which $e_g(Z(a))=j$, where $Z=(f|_U)^{-1}$.
Except for a family of integrated count $o(T(r,f))$, the restriction of $g\circ Z$ to $V_a$ belongs to the neighborhood of a branch arising from a germ of type $(1,j)$ at $(a,a)$.
Indeed, otherwise Proposition~\ref{prop:branch-limit}\,\ref{it:marked} and Lemma~\ref{lem:branch-lift} would give a nonconstant limit $B$ on $D_a$ with $B(a)=a$ and $e_B(a)=j$.
By Proposition~\ref{prop:model-limits}\,\ref{it:equations}, the graph of $B$ lies on a single local branch at $(a,a)$, necessarily of type $(1,j)$.
Hence $B|_{V_a}$ is one of the indicated branches, a contradiction.

At each counting radius, the map $U\mapsto(f|_U)^{-1}(V_a)$ sends the complete univalent islands over $D_a$ injectively into those over $V_a$.
For each branch $b$ on $V_a$ arising from such a germ on $C_i$, the univalent islands $U$ over $D_a$ with $(g\circ Z)|_{V_a}\in\mathcal U_b$ therefore have integrated count at most
$$
  I(r,\mathcal F_b)=\mathcal I_i(r)+o(T(r,f)),
$$
by the first assertion of the lemma.
For $i\ge1$, $X_i$ has $m_i/2$ matched points of type $(1,k)$ and $2e_i-m_i$ of type $(1,1)$, whereas the diagonal has four matched points of type $(1,1)$.
Summing over $a\in A$ and applying Lemma~\ref{lem:island-count}, we obtain the first inequality in \eqref{eq:branch-counts} for $j=k$ and the second for $j=1$.
\end{proof}

\Needspace{10\baselineskip}
\section{Proofs of the main results}\label{sec:proof}

\subsection{Logarithmic differentials}\label{subsec:logarithmic}

As above, we assume that $g$ is not a M\"obius transformation of $f$.
Recall that $E_{\ne}=\{p\in E:e_f(p)\ne e_g(p)\}$.
To estimate the diagonal contribution $\mathcal I_0(r)$ in \eqref{eq:branch-counts}, we count the zeros of a logarithmic differential whose poles are precisely the points of $E_{\ne}$.

For $t\in\C\setminus A$, set
$$
  Q_0(w)=\prod_{a\in A\setminus\{\infty\}}(w-a),\qquad \eta_t=\frac{(w-t)^2}{Q_0(w)}\,\dd w,\qquad H_t\,\dd z=f^*\eta_t-g^*\eta_t.
$$
The differential $\eta_t$ has simple poles precisely at $A$, with nonzero residues $(a-t)^2/Q_0'(a)$ at finite $a\in A$ and $-1$ at infinity.
Hence $H_t\,\dd z$ is holomorphic outside $f^{-1}(A)$, and at each shared $a$-point $p$ it has at most a simple pole with residue $(e_f(p)-e_g(p))\operatorname{Res}_a\eta_t$.
It follows that $N(r,H_t)=\bN(r,E_{\ne})$.
Since $E_1\subset E_{\ne}$, the lower bound in \eqref{eq:onesimple} shows that $H_t\not\equiv0$.
Partial fractions and the logarithmic derivative lemma~\cite[Chapter~1]{Hayman} give $m(r,H_t)=O(L(r))$.
Hence
\begin{equation}\label{eq:Ht-upper}
  N(r,0;H_t)\le \bN(r,E_{\ne})+O(L(r)).
\end{equation}

To bound $N(r,0;H_t)$ from below, we first count the zeros of the corresponding differentials on the nondiagonal model surfaces.

\begin{lemma}\label{lem:model-zeros}
For each $i\ge1$ and all but finitely many $t\in\C\setminus A$, the differential $\eta_{i,t}=x^*\eta_t-y^*\eta_t$ on $X_i$ has exactly $m_i$ zeros, counted with multiplicity, all outside $x^{-1}(A)$.
\end{lemma}

\begin{proof}
The differential $\eta_{i,t}$ is holomorphic outside $x^{-1}(A)$ and has at most simple poles on $x^{-1}(A)$.
At a matched point of unequal local degrees, the residue of $\eta_{i,t}$ is nonzero.
At an unmatched point it is a nonzero polynomial in $t$, since the residue polynomials $\operatorname{Res}_a\eta_t$ at distinct $a\in A$ are not proportional.
At a matched point $p$ of type $(1,1)$ over $a\in A$, the poles cancel.
Set $\omega=(w-a)\,\dd w/Q_0(w)$ if $a$ is finite and $\omega=w\,\dd w/Q_0(w)$ if $a=\infty$.
Since the polynomials $(w-t)^2$ span all polynomials of degree at most two as $t$ varies, $\omega$ is a linear combination of the $\eta_t$.
Moreover, $\omega$ is holomorphic and nonzero at $a$, and in a common local coordinate at $a$ the derivative of $y$ with respect to $x$ at $p$ is $-1$ by Section~\ref{subsec:local}.
Thus at $p$ we have $x^*\omega-y^*\omega=2x^*\omega\ne0$.
In a fixed local coordinate, the coefficient $c_p(t)$ of $\eta_{i,t}$ at $p$ is therefore a nonzero polynomial in $t$.

Write $n_i=|x^{-1}(A)|$ and let $\ell_i=2e_i-m_i$ be the number of matched points of type $(1,1)$.
Outside a finite subset of $\C\setminus A$, we have $\operatorname{Res}_p\eta_{i,t}\ne0$ at every unmatched point $p$ and $c_p(t)\ne0$ at every matched point $p$ of type $(1,1)$.
For every such $t$, the differential $\eta_{i,t}$ has $n_i-\ell_i$ simple poles and no zeros in $x^{-1}(A)$.
Since $n_i>\ell_i$ for $i\ge1$, the differential $\eta_{i,t}$ is not identically zero.
By Riemann--Hurwitz, as in \eqref{eq:cover-genus}, $2g(X_i)-2+n_i=2e_i$.
Since the divisor of a nonzero meromorphic differential on $X_i$ has degree $2g(X_i)-2$, the number of zeros of $\eta_{i,t}$ is
$$
  2g(X_i)-2+n_i-\ell_i=2e_i-\ell_i=m_i.
$$
\end{proof}

\Needspace{17\baselineskip}
On the diagonal $x^*\eta_t-y^*\eta_t$ vanishes identically.
The double zero of $\eta_t$ at $t$ nevertheless allows us to locate a zero of $H_t$ whenever $g\circ(f|_U)^{-1}$ is sufficiently close to the identity.

\begin{lemma}\label{lem:diagonal-zero}
Let $D$ be an ordinary disk and $t\in D$.
There is a neighborhood $\mathcal V$ of the identity map on $D$ such that every univalent island $U$ of $f$ over $D$ with $g\circ(f|_U)^{-1}\in\mathcal V$ contains a zero of $H_t$.
\end{lemma}

\begin{proof}
Fix a closed disk $K\Subset D$ centered at $t$.
For a univalent island $U$ of $f$ over $D$, put $Z=(f|_U)^{-1}$ and $B=g\circ Z$.
As $B\to\mathrm{id}$ locally uniformly on $D$, $B'\to1$ and $B'Q_0/(Q_0\circ B)\to1$ uniformly on $K$.
Thus for $B$ sufficiently close to the identity map we can choose the holomorphic square root
$$
  S(w)=\left(\frac{B'(w)Q_0(w)}{Q_0(B(w))}\right)^{1/2}
$$
near $K$ so that $S\to1$ uniformly on $K$.
Put $h(w)=w-t+S(w)(B(w)-t)$.
Then
$$
  Q_0(w)(H_t\circ Z)(w)Z'(w) =\bigl(w-t-S(w)(B(w)-t)\bigr)h(w).
$$
Since $h(w)\to2(w-t)$ uniformly on $K$ and $2(w-t)$ does not vanish on $\partial K$,
  we may choose a neighborhood $\mathcal V$ of the identity map on $D$
  such that for every $B\in\mathcal V$, the square root $S$ is defined near $K$ and
$$
  |h(w)-2(w-t)|<2|w-t|\qquad(w\in\partial K).
$$
By Rouch\'e's theorem, $h$ has exactly one zero in the interior of $K$.
Since $Q_0$ and $Z'$ do not vanish on $K$, $H_t$ has a zero in $U$.
\end{proof}

Choose $t\in\C\setminus A$ satisfying Lemma~\ref{lem:model-zeros} for all $i\ge 1$.
Join $t$ and the $x$-coordinates of the zeros of the differentials $\eta_{i,t}$ by a simple polygonal arc in $\C\setminus A$,
  and take a small Jordan neighborhood $D$ of this arc with $\overline D\cap A=\varnothing$.

For a univalent island $U$ of $f$ over $D$, put $Z=(f|_U)^{-1}$.
Let $b$ be a branch of $C_i$ on $D$, $i\ge1$.
As $g\circ Z\to b$ locally uniformly on $D$, we have $(g\circ Z)'\to b'$ locally uniformly.
Since $b(D)\subset\C\setminus A$, the coefficient $(H_t\circ Z)Z'$ converges locally uniformly to that of $\eta_{i,t}$ on the corresponding sheet in the coordinate $w=x$.
Applying Rouch\'e's theorem on small disjoint closed disks in $D$ about the zeros of $\eta_{i,t}$ on this sheet
  and using that $Z'$ does not vanish on $D$, we find a smaller neighborhood $\mathcal U_b'\subset\mathcal U_b$
  such that every island $U$ with $g\circ Z\in\mathcal U_b'$
  contains at least as many zeros of $H_t$ as there are zeros of $\eta_{i,t}$ on this sheet, counted with multiplicity.
For the identity branch $b_0=\mathrm{id}$, take $\mathcal U_{b_0}'=\mathcal U_{b_0}\cap\mathcal V$, where $\mathcal V$ is given by Lemma~\ref{lem:diagonal-zero}.
Then every island $U$ with $g\circ Z\in\mathcal U_{b_0}'$ contains a zero of $H_t$.

For each model branch $b$, let $\mathcal F_b'$ denote the family of univalent islands corresponding to $\mathcal U_b'$.
By Lemma~\ref{lem:island-counts}, we have $I(r,\mathcal F_b')=\mathcal I_i(r)+o(T(r,f))$ for every branch $b$ of $C_i$ on $D$.
Since the neighborhoods $\mathcal U_b'$ are pairwise disjoint, each island belongs to at most one of the families $\mathcal F_b'$.
Distinct islands over $D$ are themselves disjoint.
By construction, all zeros of $\eta_{i,t}$ for $i\ge1$ lie over $D$.
Counting the complete islands in $|z|<u$ and integrating with respect to $\dd u/u$, we obtain from~\eqref{eq:Ht-upper}, Lemma~\ref{lem:model-zeros} and~\eqref{eq:branch-counts}
\begin{equation}\label{eq:Ht-chain}
  \begin{aligned}
    \bN(r,E_{\ne})+o(T(r,f)) &\ge N(r,0;H_t)\\
    &\ge\mathcal I_0(r)+\sum_{i\ge 1} m_i\mathcal I_i(r)+o(T(r,f))\\
    &\ge\mathcal I_0(r)+2\bN(r,E_{1,k})+o(T(r,f)).
  \end{aligned}
\end{equation}
In particular, $2\bN(r,E_{1,k})\le\bN(r,E_{\ne})+o(T(r,f))$.
By Proposition~\ref{prop:model-limits}\,\ref{it:equations}, the same curves and the same $k$ apply to $(g,f)$.
Repeating the argument with the islands of $g$ and using $T(r,g)=T(r,f)+o(T(r,f))$ gives $2\bN(r,E_{k,1})\le\bN(r,E_{\ne})+o(T(r,f))$.
By Proposition~\ref{prop:model-limits}\,\ref{it:types},
$$
  \bN(r,E_{\ne})=\bN(r,E_{1,k})+\bN(r,E_{k,1})+o(T(r,f)).
$$
The two upper bounds now give $\bN(r,E_{1,k})=\bN(r,E_{k,1})+o(T(r,f))$.
Thus $2\bN(r,E_{1,k})=\bN(r,E_{\ne})+o(T(r,f))$.
Substituting this equality into \eqref{eq:Ht-chain} yields
\begin{equation}\label{eq:diagonal-count}
  \mathcal I_0(r)=o(T(r,f)),\qquad \sum_{i\ge 1} m_i\mathcal I_i(r)=\bN(r,E_{\ne})+o(T(r,f)).
\end{equation}

The shared points outside $E_{1,1}\cup E_{\ne}$ are multiple for both functions and hence have reduced count $o(T(r,f))$ by~\eqref{eq:onesimple}.
By~\eqref{eq:fourcount}, \eqref{eq:branch-counts} and~\eqref{eq:diagonal-count},
$$
  \begin{aligned}
    2T(r,f)&=D_A(r)+o(T(r,f))\\
    &=\bN(r,E_{1,1})+\bN(r,E_{\ne})+o(T(r,f))\\
    &\le 2\sum_{i\ge 1} e_i\mathcal I_i(r)+o(T(r,f)).
  \end{aligned}
$$
Conversely, each $C_i$ has $e_i$ branches on $D$, and the branch neighborhoods are pairwise disjoint.
Lemma~\ref{lem:island-counts} therefore gives $\sum_{i\ge 1} e_i\mathcal I_i(r)\le I_1(r,D)+o(T(r,f))$.
Since $I_1(r,D)=T(r,f)+o(T(r,f))$ by~\eqref{eq:island}, we conclude that
\begin{equation}\label{eq:total-count}
  \sum_{i\ge 1} e_i\mathcal I_i(r)=T(r,f)+o(T(r,f)).
\end{equation}

\subsection{Zeros of the model equation}\label{subsec:equation}

For each nondiagonal curve $C_i$, $i\ge 1$, listed for $A$ in Table~\ref{tab:model-curves}, let $P_i(X,Y)$ be its defining polynomial, and put
$$
  P(X,Y)=\prod_{i\ge 1}P_i(X,Y),\qquad d=\sum_{i\ge 1}e_i.
$$
Then we have $\deg_X P=\deg_Y P=d$.
We shall prove that $P(f,g)\equiv 0$.

For each $a\in A$, by Section~\ref{subsec:local}, the local branches of $P=0$ at the point $(a,a)$
  consist of one branch of type $(1,k)$, one of type $(k,1)$, and, when $k\ge 3$, a third branch of type $(1,1)$.
Specifically, we have:
\begin{itemize}
  \item
    When $k=2$, one branch lies on $\hyperref[eq:model-gundersen]{C_3}$ and the other on $\hyperref[eq:model-gundersen-transpose]{C_4}$.
  \item
    When $k=3$, the branches of types $(1,3)$ and $(3,1)$ lie on $\hyperref[eq:model-reinders]{C_5}$,
      while the branch of type $(1,1)$ lies on $\hyperref[eq:model-reciprocal]{C_1}$ for $a\in\{1,-1\}$
      and on $\hyperref[eq:model-negative]{C_2}$ for $a\in\{0,\infty\}$.
  \item
    When $k=4$, all three branches lie on $\hyperref[eq:model-steinmetz]{C_6}$.
\end{itemize}
In a common local coordinate $(u,v)$ centered at $(a,a)$, each branch is smooth, and the branches of types $(1,k)$, $(k,1)$, and $(1,1)$ have tangent slopes $0$, $\infty$, and $-1$, respectively.
In particular, the local branches at $(a,a)$ meet transversely.

The number $h$ of branches at $(a,a)$ is independent of $a$.
There are $h$ matched points over each $a\in A$ and, by Table~\ref{tab:model-data}, $2e_i$ matched points on each $X_i$, $i\ge1$.
Hence
$$
  4h=\sum_{i\ge1}2e_i=2d.
$$
No two unmatched points have the same image under $(x,y)$.
Indeed, for $k=2$ their images are $(1,-1/8),(0,\infty)$ and the two transposed pairs by \eqref{eq:gparam}.
For $k=3$ they are $(1,-1),(-1,1),(0,\infty),(\infty,0)$, and for $k=4$ there are none.

Let $P_Y$ denote the partial derivative of $P$ with respect to $Y$.
Since $x$ is unramified on $X_i\setminus x^{-1}(A)$, a point $p\in X_i\setminus x^{-1}(A)$ is a zero of $P_Y(x,y)$ if and only if another local branch of $P=0$ passes through $(x(p),y(p))$.

\begin{lemma}\label{lem:ordinary-zeros}
For each $i\ge 1$, the function $P_Y(x,y)$ on $X_i$ satisfies
$$
  \sum_{p\in X_i\setminus x^{-1}(A)}\ord_p P_Y(x,y)=de_i-R_i.
$$
\end{lemma}

\begin{proof}
For each $i\ge1$, the irreducible factor $P_i$ occurs only once in $P$ and has positive degree in $Y$.
Thus $P_Y(x,y)$ does not vanish identically on $X_i$.
For $p\in X_i$, we use a reduced local equation $F(u,v)=0$ of $P=0$ at $(x(p),y(p))$.
In reciprocal coordinates $u=1/X$ at $X=\infty$ and $v=1/Y$ at $Y=\infty$, the three charts give
$$
  u^dP(1/u,Y),\qquad v^dP(X,1/v),\qquad u^dv^dP(1/u,1/v).
$$
Since $\deg_X P=\deg_Y P=d$, the first has no factor $u$, the second no factor $v$, and the third neither.
All three equations are reduced, since a repeated factor would give a repeated factor of $P$ after inversion.
We put
$$
  \nu(p)=\ord_p\left(\frac{\partial F}{\partial v}(u\circ x,v\circ y)\right).
$$
Since $\partial(UF)/\partial v=U\,\partial F/\partial v$ along $F=0$ for any local unit $U$, the order $\nu(p)$ does not depend on the choice of $F$.

If $x(p)\notin A$, we have $x(p),y(p)\in\C$, so $\nu(p)=\ord_p P_Y(x,y)$.
Along $P(x,y)=0$, the derivatives in reciprocal coordinates at the poles of $x$ and $y$ are
$$
  \begin{aligned}
    \left.\frac{\partial}{\partial Y}\bigl(u^dP(1/u,Y)\bigr) \right|_{u=1/x,\,Y=y} &= x^{-d}P_Y(x,y),\\
    \left.\frac{\partial}{\partial v}\bigl(v^dP(X,1/v)\bigr) \right|_{X=x,\,v=1/y} &= -y^{2-d}P_Y(x,y),\\
    \left.\frac{\partial}{\partial v}\bigl(u^dv^dP(1/u,1/v)\bigr) \right|_{u=1/x,\,v=1/y} &= -x^{-d}y^{2-d}P_Y(x,y).
  \end{aligned}
$$
Since $\sum_{p\in X_i}\ord_p P_Y(x,y)=0$ and both $x$ and $y$ have degree $e_i$, we obtain
$$
  \sum_{p\in X_i}\nu(p) =\sum_{p\in X_i}\ord_p P_Y(x,y)+de_i+(d-2)e_i =2(d-1)e_i.
$$

At a matched point $p$ over $a\in A$, we may take $F=F_1\cdots F_h$, where each $F_j$ defines one of the $h$ smooth branches and $F_1$ defines the branch at $p$.
Along this branch we have $F_1=0$, so we have
$$
  \frac{\partial F}{\partial v} =\frac{\partial F_1}{\partial v}\prod_{j=2}^h F_j.
$$
By transversality, each factor $F_j$ with $2\le j\le h$ vanishes to order one at $p$.
In local coordinates $(u,v)$ centered at $(a,a)$, we may take $F_1(u,v)=v-\phi(u)$ if $e_x(p)=1$ and $F_1(u,v)=u-\psi(v)$ otherwise, where the functions $\phi$ and $\psi$ are holomorphic.
In either case, $\partial F_1/\partial v$ has order $e_x(p)-1$ at $p$.
Thus $\nu(p)=e_x(p)-1+h-1$ at a matched point $p$.
At an unmatched point $p$, both projections are simple and no other branch passes through $(x(p),y(p))$, so $\nu(p)=0$.

Since all ramification of $x$ occurs at the $2e_i$ matched points and $d=2h$, we obtain
$$
  \sum_{p\in X_i\setminus x^{-1}(A)}\ord_p P_Y(x,y) =2(d-1)e_i-R_i-2e_i(h-1)=de_i-R_i.
$$
\end{proof}

\Needspace{5\baselineskip}
\pdfbookmark[3]{Proof of Theorem \ref*{thm:main}}{proof-main}
\phantomsection\label{proof:main}
\begin{proof}[Proof of Theorem~\ref{thm:main}]
If $g=M\circ f$ for a M\"obius transformation $M$, we clear denominators to obtain a polynomial relation between $f$ and $g$.
Otherwise, after applying a common M\"obius transformation to $(f,g)$, we assume the normalization of Proposition~\ref{prop:model-limits} and argue by contradiction.
Suppose that $P(f,g)\not\equiv 0$.

Choose reduced entire representations $f=f_1/f_0$ and $g=g_1/g_0$, and define the entire function
$$
  \Phi=f_0^d g_0^d P(f,g).
$$
Let $N_P(r)$ denote the integrated counting function of the zeros of $\Phi$, counted with multiplicity.
At a pole of $f$ or $g$, the function $\Phi$ agrees up to a nonvanishing holomorphic factor with the pullback of the local equation in reciprocal coordinates.
Moreover, there is a constant $C>0$ such that
$$
  |\Phi|\le C(|f_0|^2+|f_1|^2)^{d/2}(|g_0|^2+|g_1|^2)^{d/2}.
$$
For $u=f,g$, the zeros of $u_0$ are precisely the poles of $u$ with the same multiplicities.
Jensen's formula for $u_0$ gives
$$
  \begin{aligned}
    M_r\bigl(\log\sqrt{|u_0|^2+|u_1|^2}\bigr) &=M_r(\log|u_0|)+m(r,u)+O(1)\\
    &=N(r,u)+m(r,u)+O(1)=T(r,u)+O(1).
  \end{aligned}
$$
Jensen's formula for $\Phi$ and the first relation in~\eqref{eq:fourcount} now give
\begin{equation}\label{eq:testdiv}
  N_P(r)\le dT(r,f)+dT(r,g)+O(1)=2dT(r,f)+o(T(r,f)).
\end{equation}

Choose an ordinary Jordan disk $D$ containing the $x$-coordinates of all zeros counted in Lemma~\ref{lem:ordinary-zeros}, as in Section~\ref{subsec:logarithmic}.
For any branch $b$ of $C_i$ on $D$, $i\ge 1$, we may write
$$
  P(w,Y)=(Y-b(w))Q_b(w,Y),\qquad Q_b(w,b(w))=P_Y(w,b(w)).
$$
For a univalent island $U$ of $f$ over $D$, put $Z=(f|_U)^{-1}$.
As $g\circ Z\to b$ locally uniformly on $D$, we have
$$
  Q_b(w,g(Z(w)))\longrightarrow P_Y(w,b(w))
$$
locally uniformly on $D$, since $Q_b$ has holomorphic coefficients.
By Rouch\'e's theorem on small disjoint closed disks in $D$ centered at the distinct zeros of $P_Y(w,b(w))$,
  we may shrink $\mathcal U_b$ so that whenever $g\circ Z\in\mathcal U_b$,
  the function $Q_b(w,g(Z(w)))$ has at least as many zeros in $D$ as $P_Y(w,b(w))$, counted with multiplicity.
Since $f$ and $g$ share $\infty$ and $\infty\notin D$, neither $f_0$ nor $g_0$ vanishes on $U$.
Because $P(w,g(Z(w)))=(g(Z(w))-b(w))Q_b(w,g(Z(w)))$ and $Z\colon D\to U$ is univalent, each zero $w\in D$ of $Q_b(w,g(Z(w)))$ yields a zero $Z(w)\in U$ of $\Phi$ with at least the same multiplicity.

The shrunk neighborhoods $\mathcal U_b$ remain pairwise disjoint.
Counting complete islands as in the derivation of~\eqref{eq:Ht-chain} and summing over the sheets,
  we obtain from Lemmas~\ref{lem:island-counts} and~\ref{lem:ordinary-zeros} an integrated zero count for $\Phi$ outside $f^{-1}(A)$ of at least
$$
  \sum_{i\ge 1}(de_i-R_i)\mathcal I_i(r)+o(T(r,f)).
$$

At a shared $a$-point $p\in f^{-1}(A)$, each of the $h$ factors of a reduced local equation of $P=0$ at $(a,a)$ vanishes to order at least one after composition with $(f,g)$.
If $p$ has type $(1,k)$, we write the branch of this type as $v=\phi(u)$ in local coordinates $(u,v)$ centered at $(a,a)$.
Then $\ord_p(v\circ g)=\ord_p(\phi\circ u\circ f)=k$, so
$$
  \ord_p(v\circ g-\phi\circ u\circ f)\ge k.
$$
The same argument applies to type $(k,1)$ with the coordinates interchanged.
By Proposition~\ref{prop:model-limits}\,\ref{it:types}, the points of $f^{-1}(A)$ therefore contribute to $N_P(r)$ at least
$$
  hD_A(r)+(k-1)\bN(r,E_{\ne})+o(T(r,f)).
$$
By~\eqref{eq:ramification} and~\eqref{eq:diagonal-count}, the ramification term in the count outside $f^{-1}(A)$ is
$$
  \sum_{i\ge 1} R_i\mathcal I_i(r) =\frac{k-1}{2}\sum_{i\ge 1} m_i\mathcal I_i(r) =\frac{k-1}{2}\bN(r,E_{\ne})+o(T(r,f)).
$$
Combining the two counts with~\eqref{eq:testdiv} and using~\eqref{eq:fourcount} and~\eqref{eq:total-count}, we obtain
$$
  \begin{aligned}
    2dT(r,f)+o(T(r,f))&\ge N_P(r)\\
    &\ge\sum_{i\ge 1}(de_i-R_i)\mathcal I_i(r) +hD_A(r)+(k-1)\bN(r,E_{\ne})+o(T(r,f))\\
    &=2dT(r,f)+\frac{k-1}{2}\bN(r,E_{\ne})+o(T(r,f)),
  \end{aligned}
$$
where we used $d=2h$.
Since $k>1$, it follows that $\bN(r,E_{\ne})=o(T(r,f))$.
This contradicts the lower bound for $\bN(r,E_1)$ in~\eqref{eq:onesimple}, since $E_1\subset E_{\ne}$.
Thus $P(f,g)\equiv 0$.
We then reverse the M\"obius transformation and clear denominators to obtain a nonzero polynomial relation between $f$ and $g$.
\end{proof}

\Needspace{9\baselineskip}
\subsection{Proofs of the corollaries}\label{subsec:corollaries}

\pdfbookmark[3]{Proof of Corollary \ref*{cor:models}}{proof-models}
\phantomsection\label{proof:models}
\begin{proof}[Proof of Corollary~\ref{cor:models}]
If $g$ is not a M\"obius transformation of $f$, the \hyperref[proof:main]{proof of Theorem~\ref*{thm:main}} gives $P(f,g)\equiv0$ in the coordinates of Proposition~\ref{prop:model-limits}.
Since the meromorphic functions on $\C$ form a field, one of the factors of $P$ vanishes identically on $(f,g)$.

Suppose that $g=M\circ f$.
When $M$ is the identity, we have \eqref{eq:model-diagonal}.
When $M$ is not the identity, each $a\in A_0$ not fixed by $M$ is omitted by $f$, as is $M^{-1}(a)$.
Since $M$ fixes at most two points and $f$ omits at most two values, $M$ fixes two values of $A_0$ and interchanges the other two.
Sending the fixed values to $0,\infty$ and one omitted value to $1$ gives $M(w)=-w$, with the other omitted value equal to $-1$.
Conjugation by $w\mapsto(1+w)/(1-w)$ gives $M(w)=1/w$.
This proves case~\ref{it:mobius}.

Conversely, take $g=f$ for the diagonal.
In case~\ref{it:mobius} take $f=e^z$ for $g=1/f$ and $f=(1+e^z)/(1-e^z)$ for $g=-f$.
In case~\ref{it:gundersen}, take $t(z)=e^z$ in~\eqref{eq:gparam}.
This function omits precisely the two parameter values $0$ and $\infty$ that correspond to the unmatched points.
Interchanging the two functions gives the transposed equation.
In cases~\ref{it:reinders} and \ref{it:steinmetz}, the compact Riemann surfaces $X$ in \eqref{eq:rparam} and \eqref{eq:sparam} have genus one,
  so each admits a holomorphic universal covering $\pi\colon\C\to X$.
Setting $f=x\circ\pi$ and $g=y\circ\pi$ yields nonconstant meromorphic functions on $\C$ satisfying the corresponding equation.
Since $x^{-1}(a)=y^{-1}(a)$ for every $a\in A$, these two functions share the four values in $A$ IM.

For any such pair $(f,g)$ in the normalized coordinates, let an irreducible polynomial $F\in\C[X,Y]$ satisfy $F(f,g)\equiv 0$, and let a polynomial $G\in\C[X,Y]$ satisfy $G(f,g)\equiv 0$.
Since $F$ is irreducible in $\C[X,Y]$ and has positive degree in $Y$, by Gauss's lemma, it is primitive in $\C[X][Y]$ and irreducible in $\C(X)[Y]$.
If $F$ did not divide $G$ in $\C(X)[Y]$, then $F$ and $G$ would be relatively prime in $\C(X)[Y]$.
By B\'ezout's identity in $\C(X)[Y]$, there exist polynomials $U,V\in\C[X,Y]$ and nonzero polynomials $D_1,D_2\in\C[X]$ such that
$$
  \frac{U}{D_1}F+\frac{V}{D_2}G=1.
$$
Since $f$ is nonconstant, neither $D_1(f)$ nor $D_2(f)$ vanishes identically.
Substituting $(X,Y)=(f,g)$ gives
$$
  \frac{U(f,g)}{D_1(f)}F(f,g)+\frac{V(f,g)}{D_2(f)}G(f,g)=1.
$$
Since $F(f,g)\equiv 0$ and $G(f,g)\equiv 0$, the left-hand side vanishes identically, which gives a contradiction.
Hence $F$ divides $G$ in $\C(X)[Y]$.
Then by Gauss's lemma, the polynomial $F$ divides $G$ in $\C[X,Y]$.
\end{proof}

\Needspace{6\baselineskip}
\pdfbookmark[3]{Proof of Corollary \ref*{cor:density}}{proof-density}
\phantomsection\label{proof:density}
\begin{proof}[Proof of Corollary~\ref{cor:density}]
If $g$ is a M\"obius transformation of $f$, then $e_f(z)=e_g(z)$ for every $z$, so $\tau(a)=1$ for all four values.

Otherwise, we write $A_0$ for the original set of shared values and $M_0$ for the common M\"obius transformation in Proposition~\ref{prop:model-limits}.
We put
$$
  A=M_0(A_0),\qquad X=M_0\circ f,\qquad Y=M_0\circ g.
$$
By the proof of Corollary~\ref{cor:models}, $(X,Y)$ lies on some $C_i$ listed for $A$ in Table~\ref{tab:model-curves}, with $3\le i\le6$.
Since $M_0$ preserves local degrees, for every $a\in A_0$ we have
$$
  X^{-1}(M_0(a))=f^{-1}(a),\qquad \{z:X(z)=Y(z)=M_0(a),\ e_X(z)=e_Y(z)\}=E_a^{=}.
$$
Thus the two reduced counts at $M_0(a)$ agree with the corresponding counts at $a$ for every $r$.
We henceforth denote $X,Y$ by $f,g$.

We can write $f=x\circ H$ and $g=y\circ H$ for a holomorphic map $H\colon\C\to X_i$.
Indeed, let $Z_0$ be the set of points $z\in\C$ where $(f(z),g(z))$ is a singular point of $C_i$.
Since $f$ is nonconstant, $Z_0$ is discrete.
On $\C\setminus Z_0$, the pair $(f,g)$ determines a unique holomorphic map $H\colon\C\setminus Z_0\to X_i$ satisfying $f=x\circ H$ and $g=y\circ H$.
In a sufficiently small neighborhood of any $z_0\in Z_0$, the pair $(f,g)$ lies on a single local branch of $C_i$ by the identity theorem.
On this branch, since $x$ is unramified outside $x^{-1}(A)$ and every point over $A$ has $e_x=1$ or $e_y=1$ by Section~\ref{subsec:local}, either $x$ or $y$ has local degree one.
If $x$ has local degree one on this branch, then $x$ maps a small neighborhood $W\subset X_i$ of the corresponding point biholomorphically onto a neighborhood of $f(z_0)$.
Since $f=x\circ H$, we have
$$
  H=(x|_W)^{-1}\circ f
$$
on a punctured neighborhood of $z_0$.
Then the right-hand side extends $H$ holomorphically to $z_0$.
If $y$ has local degree one, the same argument applies with $H=(y|_W)^{-1}\circ g$.
Thus $f=x\circ H$ and $g=y\circ H$ hold on all of $\C$.
In particular, multiplicativity of local degrees gives
$$
  e_f(z)=e_x(H(z))e_H(z),\qquad e_g(z)=e_y(H(z))e_H(z)
$$
for every $z\in\C$.

For $a\in A$, we put $S_a=\{p\in X_i:x(p)=y(p)=a\}$.
We claim that
\begin{equation}\label{eq:matched-count}
  \bN(r,H^{-1}(p))=\frac{1}{e_i}T(r,f)+o(T(r,f)) \qquad (p\in S_a).
\end{equation}
For a fixed $p\in S_a$, the points $z\in H^{-1}(p)$ with $e_H(z)>1$ belong to $E_{\ge2}$ and contribute $o(T(r,f))$ by \eqref{eq:onesimple}.

We first consider the case $e_x(p)=1$.
For $z\in H^{-1}(p)$ with $e_H(z)=1$, we have $e_f(z)=e_x(p)e_H(z)=1$.
We may choose $D_a$ in Lemma~\ref{lem:island-count} so small that $x$ has a local inverse $\sigma\colon D_a\to X_i$ with $\sigma(a)=p$.

Fix an ordinary disk $V_a\Subset D_a\setminus\{a\}$ and set $b=(y\circ\sigma)|_{V_a}$.
Let $\mathcal F_p$ be the family of univalent islands $U$ of $f$ over $D_a$ whose unique $a$-point lies in $H^{-1}(p)$.
Since the points of $H^{-1}(p)$ with $e_H(z)>1$ contribute $o(T(r,f))$, Lemma~\ref{lem:island-count} gives
$$
  \bN(r,H^{-1}(p))\le I(r,\mathcal F_p)+o(T(r,f)).
$$
For each $U\in\mathcal F_p$, set $Z=(f|_U)^{-1}$.
Then $x\circ H\circ Z=\mathrm{id}$ on $D_a$ and $H(Z(a))=p$.
By uniqueness of the local inverse and the identity theorem, $H\circ Z=\sigma$ on $D_a$.
Thus
$$
  (g\circ Z)|_{V_a}=(y\circ H\circ Z)|_{V_a}=(y\circ\sigma)|_{V_a}=b.
$$
For each $u>0$, the map $U\mapsto(f|_U)^{-1}(V_a)$ sends the islands in $\mathcal F_p$ that are complete at radius $u$ injectively into those in $\mathcal F_b$ that are complete at the same radius.
Integration with respect to $\dd u/u$ gives $I(r,\mathcal F_p)\le I(r,\mathcal F_b)$.
By Lemma~\ref{lem:island-counts},
$$
  \bN(r,H^{-1}(p))\le I(r,\mathcal F_b)+o(T(r,f)) =\mathcal I_i(r)+o(T(r,f)).
$$

If $e_x(p)>1$, then $e_y(p)=1$ by Section~\ref{subsec:local}.
On $X_i$ the pair $(y,x)$ parametrizes the transpose $C_\ell$ of $C_i$, where
$$
  (i,\ell)\in\{(3,4),(4,3),(5,5),(6,6)\},\qquad e_\ell=e_i.
$$
By Proposition~\ref{prop:model-limits}, we may repeat the argument for $(g,f)=(y\circ H,x\circ H)$ in the same coordinates.
This gives
$$
  \bN(r,H^{-1}(p))\le\mathcal I_\ell^{(g,f)}(r)+o(T(r,g)),
$$
where $\mathcal I_\ell^{(g,f)}(r)$ denotes the count for $C_\ell$ defined in Section~\ref{sec:counts} using the islands of $g$.

Applying~\eqref{eq:total-count} to each pair and using $T(r,g)=T(r,f)+o(T(r,f))$ from~\eqref{eq:fourcount}, we obtain in both cases
\begin{equation}\label{eq:matched-upper}
  \bN(r,H^{-1}(p))\le\frac{1}{e_i}T(r,f)+o(T(r,f)).
\end{equation}

By Table~\ref{tab:model-data}, there are exactly $2e_i$ matched points, so all $2e_i$ upper bounds hold outside a common exceptional set of radii of finite linear measure.
Since $f$ and $g$ share each $a\in A$ IM, we have $f^{-1}(a)=g^{-1}(a)=H^{-1}(S_a)$.
Therefore, by \eqref{eq:fourcount}, we have
$$
  \sum_{a\in A}\sum_{p\in S_a}\bN(r,H^{-1}(p)) =D_A(r)=2T(r,f)+o(T(r,f)).
$$
Given $p_0\in\bigcup_{a\in A}S_a$, it follows from~\eqref{eq:matched-upper} that
$$
  \begin{aligned}
    \bN(r,H^{-1}(p_0)) &=2T(r,f)+o(T(r,f))-\sum_{a\in A}\sum_{p\in S_a\setminus\{p_0\}}\bN(r,H^{-1}(p))\\
    &\ge\left(2-\frac{2e_i-1}{e_i}\right)T(r,f)+o(T(r,f))\\
    &=\frac{1}{e_i}T(r,f)+o(T(r,f)).
  \end{aligned}
$$
Combining this inequality with~\eqref{eq:matched-upper}, we obtain~\eqref{eq:matched-count}.

For each $a\in A$, the computations following \eqref{eq:gparam}, \eqref{eq:rparam} and \eqref{eq:sparam}
  give $|S_a|=1,2,3$ in cases~\ref{it:gundersen}, \ref{it:reinders} and~\ref{it:steinmetz}, respectively.
Thus $|S_a|=e_i/2$ in all three cases, and by \eqref{eq:matched-count} we obtain
$$
  \bN(r,a)=\sum_{p\in S_a}\bN(r,H^{-1}(p)) =\frac{|S_a|}{e_i}T(r,f)+o(T(r,f)) =\tfrac12 T(r,f)+o(T(r,f)).
$$
In particular, none of the four values is omitted.

At a common $a$-point $z$, the local degrees of $f$ and $g$ agree precisely when $H(z)$ has type $(1,1)$.
In cases~\ref{it:gundersen} and~\ref{it:reinders}, no point of $S_a$ has this type, so $E_a^{=}=\varnothing$ and $\tau(a)=0$.
In case~\ref{it:steinmetz}, exactly one point $p\in S_a$ has type $(1,1)$.
Hence $E_a^{=}=H^{-1}(p)$, and by \eqref{eq:matched-count} we obtain
$$
  \bN(r,E_a^{=})=\tfrac16 T(r,f)+o(T(r,f)),\qquad \tau(a)=\frac{1/6}{1/2}=\frac13.
  \eqno\hbox{\qedhere}
$$
\end{proof}

\Needspace{6\baselineskip}
\pdfbookmark[3]{Proof of Corollary \ref*{cor:cm}}{proof-cm}
\phantomsection\label{proof:cm}
\begin{proof}[Proof of Corollary~\ref{cor:cm}]
By Corollary~\ref{cor:density}, the inequality $\tau(a)>1/3$ for one shared value implies that $g\equiv M\circ f$ for some M\"obius transformation $M$.
Hence $e_f(z)=e_g(z)$ for every $z$, so all four values are shared CM.
If $a$ is shared CM, then $\tau(a)=1$ by definition, even when $a$ is omitted.
\end{proof}

\Needspace{7\baselineskip}
\pdfbookmark[1]{References}{bibliography}

\medskip
\noindent
\begin{minipage}{\linewidth}
\linespread{1.15}\small
\emph{Z.-T.~Wen}\\
\textsc{Shantou University, Department of Mathematics,\\
Daxue Road No.~243, Shantou 515063, China}\\
\texttt{Email: \href{mailto:zhtwen@stu.edu.cn}{zhtwen@stu.edu.cn}}
\par

\bigskip
\noindent
\emph{S.-J.~Wu}\\
\textsc{Shantou University, Department of Mathematics,\\
Daxue Road No.~243, Shantou 515063, China}\\
\texttt{Email: \href{mailto:20sjwu@stu.edu.cn}{20sjwu@stu.edu.cn}}
\par

\bigskip
\noindent
\emph{Q.-Y. Yao}\\
\textsc{Shantou University, Department of Mathematics,\\
Daxue Road No.~243, Shantou 515063, China}\\
\texttt{Emails: \href{mailto:22qyyao@stu.edu.cn}{22qyyao@stu.edu.cn}, \href{mailto:qingyeyao26@gmail.com}{qingyeyao26@gmail.com}}
\end{minipage}

\end{document}